\documentclass[11pt]{article}
\usepackage[left=0.8in,right=0.8in, top=0.8in,bottom=1in]{geometry}
\usepackage{graphics}
\usepackage{amsmath}
\usepackage{amsfonts}
\usepackage{latexsym}
\usepackage{amssymb, mathabx}
\usepackage{amsthm}
\usepackage{graphicx}
\usepackage{epstopdf}
\usepackage{multicol,multirow}
\usepackage{hyperref, enumitem}
\usepackage{mathtools}
\usepackage{cases}
\usepackage{amsthm}

\usepackage{xcolor}

\usepackage{stmaryrd}

\usepackage{comment}
\usepackage{dirtytalk}

\usepackage[title]{appendix}

\newtheorem{lemma}{Lemma}[section]
\newtheorem{proposition}[lemma]{Proposition}
\newtheorem{theorem}[lemma]{Theorem}
\newtheorem{corollary}[lemma]{Corollary}

\theoremstyle{definition}
\newtheorem{example}[lemma]{Example}
\newtheorem{definition}[lemma]{Definition}
\newtheorem{remark}[lemma]{Remark}
\newtheorem*{question}{Question}

\newcommand{\tto}{\rightrightarrows}

\newcommand{\proofend}{\hfill$\Box$\bigskip}

\newcommand{\lbr}{\llbracket}
\newcommand{\rbr}{\rrbracket}

\newcommand{\R}{{\mathbb R}}

\newcommand{\N}{{\mathbb N}}

\newcommand{\metric}{\langle \,, \rangle}       
\renewcommand{\div}{\mathrm{div} \,}

\newcommand{\diff}{\mathrm{Diff}}

\newcommand{\svect}{\mathrm{SVect}}
\newcommand{\vect}{\mathrm{Vect}}

\newcommand{\mdiff}{\mathrm{MDiff}}
\newcommand{\mvect}{\mathrm{MVect}}
\newcommand{\mdens}{\mathrm{MDens}}

\newcommand{\mo}{\mathrm{M}\Omega^1}
\newcommand{\mv}{\mathrm{MV}}
\newcommand{\gdiff}{\mathrm{GDiff}}
\newcommand{\gvect}{\mathrm{GVect}}
\newcommand{\gdens}{\mathrm{GDens}}

\usepackage{bm}

\newcommand{\bbeta}{{\pmb{\beta}}}

\newcommand{\brho}{{\pmb{\rho}}}
\newcommand{\bphi}{{\pmb{\phi}}}
\newcommand{\bpsi}{{\pmb{\psi}}}

\newcommand{\bc}{{\pmb{c}}}
\newcommand{\bu}{{\pmb{u}}}
\newcommand{\bv}{{\pmb{v}}}

\newcommand{\bF}{{\pmb{f}}}

\newcommand{\bg}{{\pmb{g}}}

\newcommand{\bmu}{{\pmb{\mu}}}
\newcommand{\bnu}{\pmb{\nu}}
\newcommand{\bxi}{{\pmb{\xi}}}
\newcommand{\balpha}{{\pmb{\alpha}}}

\newcommand{\um}{\bar{u}_\bmu}
\newcommand{\am}{\bar{\alpha}_\bmu}

\newcommand{\vol}{\mathrm{vol}_M}
\renewcommand{\L}{\mathcal L}
\newcommand{\src}{\mathrm{src}}
\newcommand{\trg}{\mathrm{trg}}

\newcommand{\Ker}{\mathrm{Ker}}

\newcommand{\grad}{\mathrm{Grad}}

\newcommand{\g}{\mathfrak{g}}

\newcommand{\id}{\mathrm{id}}

\newcommand{\A}{\mathcal{A}}
\newcommand{\D}{\mathcal{D}}
\newcommand{\I}{\mathcal{I}}
\renewcommand{\H}{\mathcal{H}}
\newcommand{\F}{\mathcal{F}}
\renewcommand{\P}{\mathcal{P}}
\newcommand{\G}{{\mathcal G}}
\newcommand{\B}{{\mathcal B}}
\newcommand{\X}{{\mathfrak{X}}}

\title{Multiphase fluid flows on Riemannian manifolds with boundary}
\author{Daniele Giannetto\footnote{Corresponding author: Daniele Giannetto; Email: daniele.giannetto@mail.utoronto.ca}}
\date{\today}

\begin{document}

\maketitle

\begin{abstract}
We extend the variational geometric description of generalized flows and multiphase fluids as geodesics on groupoids to Riemannian manifolds with smooth boundary. We show that for fluids all of whose phase velocities are tangent to the boundary, the multiphase Euler equations admit a geodesic and Hamiltonian description provided that the \emph{boundary is totally geodesic}. This description is achieved in terms of a Lie groupoid of multiphase diffeomorphisms and the Poisson geometry of the dual of its associated Lie algebroid.
We then investigate two alternative boundary conditions. In particular, requiring all phase velocities to agree along the boundary allows one to extend both formulations of the multiphase Euler equations to the case of any smooth boundary. In contrast, we show that requiring only the weighted velocity field of the fluid to be tangent to the boundary is incompatible with the Lie groupoid framework.
\end{abstract}

\tableofcontents

\section{Introduction}

In classical hydrodynamics, the evolution of an ideal (i.e. inviscid and incompressible) fluid in an open bounded domain $D$ of Euclidean space is governed by the Euler equation
\[\partial_t u + (u\cdot \nabla) u = -\nabla p,\]
supplemented by the incompressibility condition $\div u = 0$.
From a geometric perspective, Arnold \cite{Arn1966} showed that such an equation describes the velocity along a geodesic on the group of volume-preserving diffeomorphisms with respect to the right-invariant $L^2$-metric. This insight laid the foundations of geometric hydrodynamics, providing a powerful variational framework for studying the geometry and topology of fluid flows, their Hamiltonian structures, and associated conservation laws (cf. \cite{ArnKh2021}). However, Shnirelman \cite{Shn1987} showed that the geodesic distance induced by the $L^2$-metric need not be realized by a minimizing geodesic between two given configurations of the fluid.

To overcome this difficulty, Brenier \cite{Br1989, Br1999} introduced the notion of \emph{generalized incompressible flows} (or simply \emph{generalized flows}), which can be interpreted (at least formally) as an extension of the classical hydrodynamical model by allowing the fluid to consist of multiple phases that can freely penetrate each other without resistance, subject only to the conservation of total density. Remarkably, Brenier showed that, under suitable assumptions, the least-action problem for ideal fluids admits minimizers in the class of generalized flows. Generalized flows may involve fluid models of infinitely many and even a continuum of phases, so we separately treat the case of fluids of finitely many phases, which we refer to as \emph{multiphase (incompressible) flows}.
Multiphase and generalized flow models arise in several areas of interest, including plasma physics \cite{Gr1996} and the dynamics of homogenized vortex sheets in ideal fluids \cite{Br1997}. However, they do not naturally fit into Arnold's original framework as they do not admit a group symmetry. 

More recently, Izosimov and Khesin extended Arnold's approach by introducing Lie groupoids into geometric hydrodynamics. Lie groupoids can be thought of as Lie groups with a partially defined multiplication.\footnote{A brief introduction to Lie groupoids and their most relevant properties is given in Appendix \ref{app:groupoids}.} A typical model for Lie groupoids is presented by a fluid with dynamic boundary, where one can compose only diffeomorphisms with matching domains and images. Izosimov and Khesin developed a unified geometric framework that describes both classical and homogenized vortex-sheet dynamics \cite{IzKh2018}, as well as multiphase and generalized flows on compact Riemannian manifolds without boundary \cite{IzKh2023}. In particular, they showed that generalized flow dynamics can be interpreted as geodesic dynamics on suitable groupoids of generalized diffeomorphisms equipped with a right-invariant $L^2$-type metric \cite[Theorem 4.4]{IzKh2023}. Furthermore, they showed that the corresponding geodesic equations arise as Hamiltonian equations of Euler–Arnold type associated with these geometric structures \cite[Theorem 4.2]{IzKh2023}.

The purpose of the present paper is to derive similar geodesic and Hamiltonian formulations for multiphase and generalized flow dynamics on compact Riemannian manifolds with nonempty boundary. For an ideal fluid, one usually complements the Euler equation with the \emph{impermeability condition}, requiring that the fluid velocity is tangent to the boundary. In the present work we investigate several generalizations of this boundary condition to the multiphase setting, studying their compatibility with the geometric framework developed in \cite{IzKh2023}. This turns out to be a non-trivial task, as neither of natural options corresponds to a natural extension of the Hodge decomposition to the multiphase setting, which we also discuss.

\subsection{Overview of the main results}

Let $M$ be a compact oriented smooth Riemannian manifold without boundary. The evolution of the velocity fields of a fluid with $n$ phases in $M$ (under no external forces) is governed by the \emph{multiphase Euler equations}:
\begin{equation}\label{multiphase_flow_intro}
\begin{cases}
\partial_t (\rho_ju_j) +\div(\rho_ju_j\otimes u_j) + \rho_j \nabla p = 0, \\
\partial_t \rho_j + \div(\rho_ju_j) = 0,\\
\div\left(\sum\nolimits_{j=1}^n\rho_ju_j\right) = 0,
\end{cases}
\end{equation}
where $j=1,\ldots, n$. Here $u_j$, $\rho_j$ denote the velocity field and density function of the $j$-th phase of the fluid respectively, while $p= p(t,x)$ is a pressure function that is common to all phases. Notice that the pressure field $\nabla p$ is completely determined by the velocities $u_j$ and densities $\rho_j$ only. Indeed, it is the unique solution, up to an additive constant, to the Poisson equation
\begin{equation}\label{pressure}
\Delta p = -\div\left(\sum\nolimits_{j=1}^n\div(\rho_ju_j\otimes u_j)\right).
\end{equation}
From a geometrical perspective, this is a consequence of the Helmholtz--Hodge decomposition for vector fields in $M$, which establishes that every $v\in \vect(M)$ decomposes uniquely into a divergence-free part and a gradient part (cf. Proposition \ref{prop:hh_nb}). Equation \eqref{pressure} is equivalent to requiring that the pressure field $\nabla p$ coincides with the gradient part of the vector field $-\sum\nolimits_{j=1}^n\div(\rho_ju_j\otimes u_j)$.

Similarly, if $M$ has boundary $\partial M\neq \varnothing$, we recall that every vector field $v\in \vect(M)$ decomposes uniquely into a divergence-free part which is also tangent to the boundary and a gradient part (cf. Proposition \ref{prop:hh_b}). Since for the multiphase Euler equations the divergence-free condition is applied to the weighted velocity field $\sum_j \rho_j u_j$ only (and not to the single velocity fields $u_j$), one may try to define impermeability in the same way. We refer to the assumption that the weighted velocity field is tangent to the boundary as the \emph{weighted impermeability condition}. This assumption allows the individual phases to transport mass across the boundary, provided that the total fluid mass is conserved.

\begin{remark}

We show that the weighted impermeability condition corresponds to a family of orthogonal decompositions of $\vect(M)^n$ that naturally extends the classical Helmholtz--Hodge decomposition for Riemannian manifolds with boundary (see Theorem \ref{thm:mult_hh_b}). If the multiphase Euler equation is supplemented with weighted impermeability, the Poisson equation \eqref{pressure} is naturally supplemented by the Neumann boundary condition
$$g(\nabla p, N) = - g\left(\sum\nolimits_j\div(\rho_ju_j\otimes u_j), N\right),$$
which automatically satisfies the compatibility condition for the Neumann problem in a Riemannian manifold with boundary (thanks to the divergence theorem) and hence yields a unique solution $p$, up to an additive constant.

\end{remark}

Nevertheless, this boundary condition is incompatible with the Hamiltonian framework developed in \cite{IzKh2023}. Indeed, we prove that there are solutions to the multiphase Euler equations that satisfy weighted impermeability and whose associated total energy is not conserved (see Proposition \ref{prop:non_conservation_energy}). This leads to the following natural problem.

\begin{question}

Which boundary conditions on the phase velocities $u_j$ allow 
the geodesic and Hamiltonian formulations of the multiphase Euler 
equations \eqref{multiphase_flow_intro} to be extended to the case 
of manifolds with nonempty boundary?

\end{question}

A partial answer to the above question is given by the \emph{phasewise impermeability condition}, which requires each phase velocity $u_j$ to be tangent to the boundary. This assumption has been considered by Brenier in his study of variational solutions to homogenized vortex sheet equations \cite{Br1997}. However, it turns out that in general the geodesic and Hamiltonian frameworks for the multiphase Euler equations with phasewise impermeability hold only under suitable assumptions on the geometry of the boundary (in the Euclidean case, a flat boundary is enough).

\begin{theorem}[= Theorem \ref{thm:Main2}]\label{thm:main2_intro}
Let $(M,g)$ be a compact connected oriented Riemannian manifold with smooth boundary $\partial M\neq\varnothing$. If $\partial M$ is totally geodesic in $M$ (i.e. the second fundamental form of $\partial M$ vanishes identically), the multiphase Euler equations with phasewise impermeability
\begin{equation}\label{multiphase_flow_phaseimperm}
  \begin{cases}
    \partial_t (\rho_ju_j) +\div(\rho_ju_j\otimes u_j) + \rho_j \nabla p = 0, \\
    \partial_t \rho_j + \div(\rho_ju_j) = 0,\\
    \div\left(\sum\nolimits_{j=1}^n\rho_ju_j\right) = 0,\\
    u_j|_{\partial M}\in T\partial M,
  \end{cases}
\end{equation}
for all $j=1,\ldots, n$, describe the Eulerian velocity of geodesics for a right-invariant $L^2$-metric on the space of multiphase fluid configurations. Equivalently, they are groupoid Euler-Arnold equations corresponding to the $L^2$-metric on the space of multiphase velocity fields.
\end{theorem}

\begin{remark}

We also prove that the common pressure field $\nabla p$ is completely determined by the phase velocities $u_j$ and densities $\rho_j$ only. 
More precisely, the function $p$ is a solution of the homogeneous Neumann boundary value problem
\begin{equation*}
  \begin{cases}
  -\Delta p = \div\left(\sum_{j=1}^n 
  \div(\rho_j u_j\otimes u_j)\right) & \mbox{in } M,\\
  g(\nabla p,N)=0 & \mbox{on } \partial M.
  \end{cases}
\end{equation*}
In particular, we verify that the compatibility condition for the Neumann problem is satisfied, ensuring the existence of a unique pressure field $\nabla p$.

\end{remark}

The space of multiphase fluid configurations carries a natural Lie groupoid structure, whose detailed construction is developed in Section \ref{sec:kinematics_fluids}. Moreover, by identifying the space of multiphase fluid momenta with the dual of the space of multiphase velocities, we have the following.

\begin{theorem}[= Theorem \ref{thm:Main}]\label{thm:main_intro}
Suppose that $\partial M$ is totally geodesic in $M$. Then the multiphase Euler equations with phasewise impermeability 
\eqref{multiphase_flow_phaseimperm}, written in terms of the 
fluid momenta $[\balpha]:=[(u_1^\flat,\ldots, u_n^\flat)]$ and multiphase densities $\bmu:= (\rho_1, \ldots, \rho_n)\, \vol$, take the form
\begin{equation*}
  \begin{cases}
    \partial_t[\balpha]+\left[i_\bu d \balpha + \tfrac{1}{2}d i_\bu\balpha\right]=0,\\
    \partial_t\bmu+\mathcal{L}_{\bu}\bmu=0,
  \end{cases}
\end{equation*}
where $u_j^\flat$ are metric dual to phase velocities $u_j$. These are Hamiltonian equations on the space of fluid momenta 
with respect to its natural Poisson structure and the Hamiltonian 
given by the $L^2$-kinetic energy.
\end{theorem}

Here, square brackets denote equivalence classes of tuples of 
one-forms modulo diagonal exact one-forms, and all operations act on tuples componentwise. The precise construction 
of the space of multiphase fluid momenta and its natural Poisson 
structure is given in Section \ref{subsec:dual_algebroid}.

\begin{remark}
The assumption that $\partial M$ is totally geodesic ensures that a common pressure function exists for arbitrary smooth initial data satisfying the boundary condition. Indeed, for general boundaries, imposing phasewise impermeability may lead to different Neumann boundary conditions on the individual phases, which cannot be satisfied by a common pressure.

From a geometric perspective, this obstruction is reflected in the fact that the Helmholtz--Hodge-type decompositions associated with phasewise impermeability are defined only on a proper subspace of $\vect(M)^n$ (see Theorem \ref{thm:hh_dec_restricted}). As we show in Section \ref{subsec:dual_algebroid}, this leads to a partially defined Poisson structure on the space of fluid momenta, meaning that the Hamiltonian vector field associated with the $L^2$-kinetic energy need not be defined everywhere. Equivalently, in the variational formulation, the $L^2$-metric produces a well-defined smooth geodesic spray only on a proper subbundle of the tangent bundle of the configuration space.
\end{remark}

We extend the above results to the case of arbitrary smooth boundaries (not necessarily totally geodesic) by considering a more restrictive boundary condition on the velocity fields $u_j$. We call it the \emph{coherent impermeability condition}, which requires that the velocity fields of all phases agree on the boundary and are tangent to it. Then, similar considerations lead to the following result.

\begin{theorem}[= Theorem \ref{thm:Main3} and Corollary \ref{thm:Main4}]\label{thm:main34_intro}
Let $(M,g)$ be a compact connected oriented Riemannian manifold with a smooth boundary $\partial M$ (not necessarily totally geodesic). Then the multiphase Euler equations with coherent impermeability
\begin{equation*}
  \begin{cases}
    \partial_t (\rho_ju_j) +\div(\rho_ju_j\otimes u_j) + \rho_j \nabla p = 0, \\
    \partial_t \rho_j + \div(\rho_ju_j) = 0,\\
    \div\left(\sum\nolimits_{j=1}^n\rho_ju_j\right) = 0,\\
    u_j|_{\partial M} = u_i|_{\partial M}\in T\partial M,
  \end{cases}
\end{equation*}
for all $i, j=1,\ldots, n$, describe the Eulerian velocity of geodesics on a suitably defined subgroupoid of fluid configurations with respect to the induced right-invariant $L^2$-metric. Moreover, they correspond to Hamiltonian equations on a suitably defined subspace of fluid momenta with respect to its natural Poisson structure.
\end{theorem}

\begin{remark}

The common pressure function $p$ is a solution to the Neumann boundary value problem
\begin{equation*}
  \begin{cases}
  -\Delta p = \div\left(\sum_{j=1}^n 
  \div(\rho_j u_j\otimes u_j)\right) & \mbox{in } M,\\
  g(\nabla p,N) = -g(\nabla_{u_j}u_j,N) & \mbox{on } \partial M,
  \end{cases}
\end{equation*}
for all $j=1,\ldots, n$. We show that, under coherent impermeability, the boundary data are independent of the phase index, since $\nabla_{u_j}u_j=\nabla_{u_i}u_i$ on $\partial M$ for all $i,j$. 
Moreover, we verify that the compatibility condition for the Neumann problem is satisfied, ensuring the existence of a unique pressure field $\nabla p$.

\end{remark}

\begin{remark}
As in the case of phasewise impermeability, the Helmholtz--Hodge-type decompositions associated with coherent impermeability are defined only on a proper subspace of $\vect(M)^n$ (see Theorem \ref{thm:hh_dec_restricted}), and the resulting Poisson structure on the space of fluid momenta is only partially defined. However, we show that the Hamiltonian vector field associated with the $L^2$-kinetic energy is well-defined, regardless of the geometry of $\partial M$.
\end{remark}

\subsection{Structure of the paper}

Section \ref{sec:kinematics_fluids} develops the geodesic and Hamiltonian formulations of the multiphase Euler equations with phasewise impermeability and contains the proofs of Theorems \ref{thm:main2_intro} and \ref{thm:main_intro}.
Section \ref{sec:oth_cond} establishes the corresponding geometric formulations under the coherent impermeability condition, proving Theorem \ref{thm:main34_intro}, and discusses the failure of energy conservation under the weighted impermeability condition.
Finally, Section \ref{sec:generalized_flows} briefly discusses how the formalism developed for multiphase flows with phasewise and coherent impermeability can be extended to generalized flows under the same boundary conditions.

Appendix \ref{app:hodge} presents extensions of the Helmholtz--Hodge decomposition to tuples of vector fields on Riemannian manifolds with boundary. Appendix \ref{app:groupoids} briefly reviews the Lie groupoid framework developed in \cite{IzKh2023}.

\subsection*{Acknowledgements} 
I am very grateful to Anton Izosimov and Boris Khesin for many fruitful discussions and valuable advice.

\newpage

\section{Geometry of the multiphase Euler equations with phasewise impermeability}\label{sec:kinematics_fluids}
Let $M$ be a compact connected $m$-dimensional manifold endowed with a volume form $\vol$, with a nonempty boundary $\partial M$. In this section, we assume that $M$ is filled with a multiphase fluid, whose phases can penetrate one another with no resistance in $M$. Furthermore, we assume that the boundary $\partial M$ does not interact with the fluid and is impermeable to each phase, so that no fluid mass crosses $\partial M$.

\subsection{The Lie groupoid of boundary-preserving multiphase diffeomorphisms and its Lie algebroid}

In what follows we define the Lie groupoid $\mdiff(M,\partial M)$ of multiphase volume-preserving boundary-preserving diffeomorphisms of $M$. This groupoid (or, more precisely, any of its source fibers) can be viewed as the configuration space of the multiphase fluid filling $M$.

We begin with defining the base of such a groupoid. Let $n\in \N_{\ge1}$ and let $\bc\in (\R_+)^n$ such that $\sum_{j=1}^n c_j = \int_M\vol$.

\begin{definition}\label{def:multiphase_density}
We say that a \emph{multiphase density} over $M$ is an $n$-tuple $\bmu:=(\mu_1,\ldots,\mu_n)$, where each $\mu_i$ is a top-degree form on $M$ satisfying the following conditions:
\begin{enumerate}
  \item $\sum_{j=1}^n \mu_j = \vol$;
  \item $\mu_j>0$ for all $j=1,\ldots, n$ everywhere on $M$;
  \item $\int_M\mu_j = c_j$ for all $j =1,\ldots,n$.
\end{enumerate}
We denote by $\mdens(M)$ the space of all multiphase densities over $M$.
\end{definition}

\begin{remark}
Each $\bmu\in \mdens(M)$ can be thought of as the collection of densities of the different fractions of the fluid, with prescribed masses $\bc$. Notice that $\mdens(M)$ is defined as in the case $\partial M = \varnothing$ (cf. \cite{IzKh2023}) with no extra conditions at the boundary.
\end{remark}

\begin{remark}\label{rmk:tngspacebase}
The space $\mdens(M)$ may be regarded as an embedded submanifold of the Fr\'echet space $\Omega^m(M)^n$ of tuples of top-degree forms on $M$. For each $\bmu\in \mdens(M)$ the Fr\'echet tangent space $T_\bmu\mdens(M)$ is made of tuples $\bxi:= (\xi_1,\ldots, \xi_n)\in \Omega^m(M)^n$ such that 
\begin{equation}\label{tngspacebase}
\sum\nolimits_{j=1}^n\xi_j = 0 \quad \mbox{and} \quad \int_M\xi_j = 0\; \mbox{for all } j=1,\ldots, n
\end{equation}
(notice that these are the infinitesimal versions of the conditions $\sum_{j=1}^n \mu_j =\vol$ and $\int_M\mu_j = c_j$ respectively).
\end{remark}

\begin{definition}

We define $\mdiff(M,\partial M)$ as the collection of sets of tuples 
$$(\bphi\,;\bmu, \bmu'):=(\phi_1, ..., \phi_n;\mu_1, ..., \mu_n, \mu'_1, ..., \mu'_n)$$
where $\bmu, \bmu'\in \mdens(M)$ and each $\phi_j\in \diff(M)$ is such that $(\phi_j)_*\mu_j=\mu'_j$, $\phi_j(\partial M) = \partial M$ for all $j = 1,\ldots,n$. 

\end{definition}

The source and the target of $(\bphi\,;\bmu, \bmu')\in\mdiff(M,\partial M)$ are, by definition, $\bmu$ and $\bmu'\in \mdens(M)$ respectively. Also, the partial multiplication in $\mdiff(M,\partial M)$ is given by componentwise composition of diffeomorphisms:
$$(\bpsi\,;\bmu', \bmu'')(\bphi\,;\bmu, \bmu') := (\bpsi\bphi\,;\bmu, \bmu'')\,.$$

\begin{remark}

The so-defined groupoid $\mdiff(M,\partial M)\rightrightarrows\mdens(M)$ is a transitive Lie-Fr\'echet groupoid. The proof of the Lie-Fréchet property is a standard consideration similar to that for groups of diffeomorphisms, cf. \cite{IzKh2018}, while transitivity is proved by Moser's theorem for manifolds with boundary.

\end{remark}

\begin{remark}\label{subgroupoid}
Notice that if we drop the conditions imposed on multiphase densities in the definition of the groupoid $\mdiff(M,\partial M)\rightrightarrows\mdens(M)$, we obtain the action groupoid $\diff(M,\partial M)^n\ltimes \Omega^m(M)^n$. This is the product of $n$ copies of the action groupoid $\diff(M,\partial M)\ltimes\Omega^m(M)$, corresponding to the natural action of the group $\diff(M,\partial M)$ of boundary-preserving diffeomorphisms on the space of top-degree forms $\Omega^m(M)$. Thus, $\mdiff(M,\partial M)$ can be regarded as a subgroupoid of the action groupoid $\diff(M,\partial M)^n \ltimes \Omega^m(M)^n$. 
Although $\mdiff(M,\partial M)$ is not itself an action groupoid, it inherits several important properties from the ambient action groupoid.
\end{remark}

Since $\mdiff(M,\partial M)$ is a Lie-Fréchet groupoid, its corresponding Lie algebroid $\mvect(M,\partial M)$ is well-defined as a Fréchet vector bundle over $\mdens(M)$. This Lie algebroid serves as the space of velocities for the multiphase fluid in $M$.

\begin{proposition}\label{prop:associated_algebroid}
The Lie algebroid $\mvect(M,\partial M)\to \mdens(M)$ is as follows.
\begin{enumerate}
\item The fiber of $\mvect(M,\partial M)$ over $\bmu \in \mdens(M)$, denoted $\mvect(M,\partial M, \bmu)$, consists of tuples $\bu := (u_1,\ldots,u_n)$, where each $u_j$ is a smooth vector field on $M$ which is tangent to $\partial M$ and such that
    \begin{equation}\label{divFree}
    \sum\nolimits_{j=1}^n \L_{u_j}\mu_j=0
    \end{equation}
    (in other words, the multiphase velocity field $\bu$ is \say{incompressible} with respect to the multiphase volume form $\bmu$ and the boundary $\partial M$ is impermeable to all phases).

\item  The anchor map  $\# \colon \mvect(M, \partial M) \to T \mdens(M)\,$ is given by the negative Lie derivative, 
    $$\#_{\bmu}\bu  = -\L_{\bu}\bmu:= (-\L_{u_1}\mu_1,..., -\L_{u_n}\mu_n)\,.$$
 
\item Let $U, V$ be sections of $\mvect(M,\partial M)$. Then their algebroid bracket is
    \begin{equation}\label{sectionsBracket}
    \lbr U,V\rbr(\bmu) = [U(\bmu), V(\bmu)] + {\L_{\#U(\bmu)} V - \L_{\#V(\bmu)} U\,,}
    \end{equation}
    where the first summand on the right-hand side is the componentwise Lie bracket of vector fields on $M$.
\end{enumerate}
\end{proposition}

\begin{remark}\label{connectionInExtBundle} 
The derivative {$\L_{\#U(\bmu)} V$} is defined as the unique multiphase vector field such that
$${\L_{\#U(\bmu)} V} :=\frac{d}{d t}\Big|_{t=0}{ V(\bmu(t))}\,,$$
where $\bmu(t)$ is any smooth curve in $\mdens(M)$ with $\bmu(0) = \bmu$ and the tangent vector at $\bmu$ given by ${\#U(\bmu)}$. That derivative does not have to lie in $\mvect(M,\partial M, \bmu)$, but belongs to the bigger
space  $\vect(M,\partial M)^n  := \{  (u_1,...,u_n)  \mid u_j\in \vect(M),\, u_j|_{\partial M}\in T\partial M\}$ of $n$-tuples of vector fields on $M$ (tangent to $\partial M$) with no condition \eqref{divFree}.
\end{remark}

\begin{remark}\label{remark:compensation}
Note that the first term on the right-hand side of \eqref{sectionsBracket} is not an element of $\mvect(M, \partial M, \bmu)$. Indeed, for two multiphase vector fields $\bu$ and $\bv$ satisfying $\sum\nolimits_{j}\L_{u_j}\mu_j=\sum\nolimits_{j}\L_{v_j}\mu_j=0$, their (component-wise) Lie bracket does not necessarily have this property. However, the last two terms do not have this property either (see Remark \ref{connectionInExtBundle}) and  compensate the first term.
\end{remark}

\proof[Proof of Proposition \ref{prop:associated_algebroid}]

By definition, the fiber of $\mvect(M,\partial M)$ over $\bmu\in \mdens(M)$ is defined as the tangent space to the source fiber $\mdiff(M, \partial M)_\bmu$ at $\id_\bmu$, i.e. tangent vectors to curves of the form $(\bphi(t),\bmu,\bmu(t))$ where $\bmu(t) = \bphi(t)_*\bmu$ and $\bphi(0) = (\id_M,\ldots, \id_M)$. The tangent vector to such a curve is an $n$-tuple $\bu = (u_1,\ldots, u_n)$ of vector fields on $M$ defined as $u_j:= \frac{d}{dt}\big|_{t=0}\phi_j(t)$ such that
$$\sum_{j=1}^n \L_{u_j}\mu_j = \frac{d}{dt}\Big|_{t=0} \sum\nolimits_{j=1}^n \phi_j(t)_* \mu_j = \frac{d}{dt}\Big|_{t=0} \sum\nolimits_{j=1}^n \mu_j(t) = \frac{d}{dt}\Big|_{t=0} \vol = 0.$$ 
Conversely, given any $n$-tuple of vector fields $\bu = (u_1,\ldots, u_n)$ in $\mvect(M,\partial M, \bmu)$, we construct the curve $\bphi(t) = (\Phi_t^{u_1},\ldots, \Phi_t^{u_n})$ where $\Phi_t^v:M\to M$ denotes the flow at time $t$ of $v\in \vect(M)$ such that $\Phi_0^v = \id_M$. Notice that $\bphi(t)\in \mdiff(M,\partial M)_\bmu$, $\bphi(0) = (\id_M,\ldots, \id_M)$ and $\tfrac{d}{dt}\big|_{t=0}\bphi(t) = \bu$.

The second and third statements follow from the fact that $\mvect(M,\partial M)$ is a Lie subalgebroid of the action algebroid $\vect(M,\partial M)^n \ltimes \Omega^m(M)^n$ corresponding to the action groupoid $\diff(M,\partial M)^n\ltimes \Omega^m(M)^n$ (see Remark \ref{subgroupoid}). Then, the anchor map coincides with the formula for the infinitesimal action of $\vect(M,\partial M)^n$ on $\Omega^m(M)^n$ and the bracket on sections of $\mvect(M,\partial M)$ is given by the action algebroid bracket \eqref{actionBracket}.

\proofend

\subsection{The dual algebroid and its partial Poisson structure}\label{subsec:dual_algebroid}

In this subsection, we describe the smooth dual bundle $\mvect(M,\partial M)^*$ and its natural partial Poisson structure induced by the Lie algebroid structure of $\mvect(M,\partial M)$. We will not address the functional-analytic technicalities underlying these constructions and we refer to \cite{convenientPoisson, GlocknerNeeb} for further details.

In what follows, we equip $M$ with a smooth Riemannian metric $g$ whose associated volume form is $\vol$.

\begin{definition}
We define the space of \emph{multiphase $1$-forms} $\mo(M,\partial M)$ to be the space of $n$-tuples of smooth $1$-forms $\balpha:= (\alpha_1,\ldots, \alpha_n)\in \Omega^1(M)^n$ such that 
\begin{equation*}
\alpha_i(N) = \alpha_j(N),\quad \mbox{on } \partial M
\end{equation*}
for every $i,j =1,\ldots, n$. Here $N$ is the outward-pointing unit normal vector field defined on $\partial M$ with respect to $g$.
\end{definition}
 
\begin{definition}
Let $\bmu\in \mdens(M)$. The \emph{smooth dual space} $\mvect(M,\partial M, \bmu)^*$ is defined as the space of linear continuous functionals $f \colon \mvect(M,\partial M, \bmu) \to \R$ of the form
\begin{equation}\label{eq:spairing}
f(\bu) =  \sum_{j=1}^n\int_M (i_{u_j}\alpha_j) \mu_j
\end{equation}
for some $(\alpha_1,\ldots, \alpha_n)\in \mo(M,\partial M)$.
\end{definition}

The following result gives a useful characterization of $\mvect(M,\partial M,\bmu)^*$.

\begin{proposition}\label{thm:dual_isomorphism}
  For each $\bmu\in \mdens(M)$ the smooth dual space $\mvect(M,\partial M,\bmu)^*$ is isomorphic to the quotient
  $$\mo(M,\partial M)\, /\,\delta(d C^\infty(M)),$$
  where $\delta$ is the diagonal embedding $\delta(\alpha) = (\alpha, \dots, \alpha)$.
\end{proposition}

\begin{lemma}[= Corollary \ref{cor:h_dec_restricted}]\label{lem:cc_repr}
For each $\bmu\in \mdens(M)$, every multiphase $1$-form $\balpha\in \mo(M,\partial M)$ decomposes uniquely as
$$\balpha = \balpha_{cc} + \delta(df),$$
where $\balpha_{cc}$ is such that $\balpha_{cc}^\sharp:= (\alpha_{cc,1}^\sharp,\ldots, \alpha_{cc,n}^\sharp)\in \mvect(M,\partial M, \bmu)$ and $f\in C^\infty(M)$.
\end{lemma}

\begin{remark}
  The notation $\balpha_{cc}$ stands for a \say{generalized co-closedness} condition. It generalizes the $n=1$ case, where $\mu = \vol$ and the divergence-free condition $\alpha^\sharp\in \mvect(M,\partial M,\mu) = \vect_{\mu}(M,\partial M)$ is equivalent to $d^*\alpha = 0$, where $d^*$ is the adjoint of the de Rham differential on $M$. We refer to Appendix \ref{app:hodge} for more details and for the proof of the above lemma.
\end{remark}

\begin{remark}\label{rmk:coclosed_unique}
  Let $\bmu$ be a multiphase density. Notice that each coset $[\balpha]\in \mo(M,\partial M)/\delta(dC^\infty(M))$ admits a unique representative $\balpha$ such that 
  \begin{equation}\label{eq:cc_repr}
  \balpha^\sharp\in \mvect(M,\partial M,\bmu).
  \end{equation}
  This follows directly from Lemma \ref{lem:cc_repr} by noticing that if $\balpha, \balpha'\in [\balpha]$ then $\balpha_{cc} = \balpha'_{cc}$.
\end{remark}

\proof[Proof of Proposition \ref{thm:dual_isomorphism}]

We observe that there is a surjective linear map 
$$\pi_{\bmu}: \mo(M,\partial M)\to \mvect(M,\partial M, \bmu)^*$$ defined by $\pi_\bmu(\balpha)(\bu) = \sum_{j=1}^n\int_M(i_{u_j}\alpha_j)\, \mu_j,$ for each $\balpha\in \mo(M,\partial M)$ and $\bu\in \mvect(M,\partial M,\bmu)$.
Therefore we obtain the isomorphism
$$\mvect(M,\partial M, \bmu)^* \simeq \mo(M,\partial M)\,/\,\Ker(\pi_\bmu).$$ 
To conclude, it suffices to prove $\Ker(\pi_\bmu) = \delta(dC^\infty(M))$.

\begin{enumerate}
  \item[$(\supseteq)$] Let $f\in C^\infty(M)$ and $\bu\in \mvect(M,\partial M,\bmu)$. We compute
      $$\langle \delta(df), \bu\rangle  = \sum_{j=1}^n\int_M df(u_j)\, \mu_j = \sum_{j=1}^n\left(\int_{\partial M} f\, i_{u_j}\mu_j - \int_M f\, \L_{u_j}\mu_j\right)$$
      because of Green's formula. In particular, since $(i_{u_j}\mu_j)|_{\partial M} = 0$ (each $u_j$ is tangent to $\partial M$) and $\sum_j\L_{u_j}\mu_j = 0$, we obtain $\langle \delta(df), \bu\rangle = 0$ for all $\bu\in \mvect(M,\partial M,\bmu)$. Hence $\delta(dC^\infty(M))\subseteq \Ker(\pi_\bmu)$.
  \item[$(\subseteq)$] On the other hand, let $\balpha\in \Ker(\pi_\bmu)$. Notice that, according to Lemma \ref{lem:cc_repr}, $\balpha_{cc}$ is a representative of $[\balpha]$ and then $\pi_\bmu(\balpha_{cc}) = 0$ (by $(\supseteq)$ above). In particular, this implies
      $$0 = \langle \balpha_{cc},\balpha_{cc}^\sharp\rangle = \sum_{j=1}^n\int_M |\alpha_{cc,\, j}^\sharp|^2\, \mu_j.$$
      Since each $\mu_j$ is positive, we deduce that $\balpha_{cc} = 0$. Hence Lemma \ref{lem:cc_repr} gives $\balpha = \delta(df)$ for some $f\in C^\infty(M)$ and $\Ker(\pi_\bmu)\subseteq \delta(dC^\infty(M))$.
\end{enumerate}

\proofend

Next, we construct the smooth dual bundle $\mvect(M,\partial M)^*\to \mdens(M)$ as the disjoint union of all the smooth dual spaces $\mvect(M,\partial M, \bmu)^*$. Notice that such a bundle is trivial, i.e. it is the projection
$$\mathrm{pr}_2:\ \mo(M,\partial M)\,/\,\delta(dC^\infty(M))\times \mdens(M)\to \mdens(M).$$
The space $\mvect(M,\partial M)^*$ can be viewed as the space of momenta for the multiphase fluid filling $M$.

\begin{remark}
For each $([\balpha],\bmu)\in \mvect(M,\partial M)^*$, there is a natural splitting
\begin{equation}\label{tanSpaceSplitting}
T_{([\balpha],\,\bmu)}\mvect(M)^* \simeq \mvect(M, \partial M, \bmu)^*\, \oplus \, T_\bmu\mdens(M)\,,
\end{equation}
where $T_\bmu\mdens(M)$ is made of $n$-tuples of top-degree forms $\bxi = (\xi_1,\ldots, \xi_n)\in \Omega^m(M)^n$ such that $\sum\nolimits_{j=1}^n\xi_j = 0$ and $\int_M\xi_j = 0$ for all $j=1,\ldots, n$ (see Remark \ref{rmk:tngspacebase}).
\end{remark}

Next, we would like to define the cotangent spaces to $\mvect(M,\partial M)^*$ by dualizing the splitting \eqref{tanSpaceSplitting}. To do so, we first recall the definition of the cotangent space to the base, $T_\bmu^*\mdens(M)$.

\begin{definition}

The \emph{smooth cotangent space to $\mdens(M)$ at $\bmu$}, denoted $T^*_\bmu \mdens(M)$, is defined to be the quotient $C^\infty_0(M)^n/\delta(C^\infty_0(M))$, where $C^\infty_0(M) = C^\infty(M)/\R$ and $\delta$ is the diagonal embedding $\delta(h)= (h,\ldots, h)$. The pairing between a coset $[\bF]\in C^\infty_0(M)^n/\delta(C^\infty_0(M))$ and a tangent vector $\bxi \in  T_\bmu \mdens(M)$ (i.e. an $n$-tuple of top-degree forms satisfying $\sum_j\xi_j =0$ and $\int_M\xi_j = 0$) is given by 
\begin{equation*}\label{eq:base_pairing}
\langle [\bF], \bxi \rangle := \sum_{j=1}^n \int_M f_j \xi_j\,.
\end{equation*}

\end{definition}

\begin{remark}
Notice that no boundary conditions arise in the description of the tangent and smooth cotangent spaces to $\mdens(M)$. Indeed, their description is analogous to that of the corresponding spaces for multiphase densities on manifolds without boundary (see \cite{IzKh2023}).
\end{remark}

\begin{definition}

The \emph{smooth cotangent space to $\mvect(M,\partial M)^*$ at ${([\balpha],\bmu)}$} is defined to be
\begin{equation}\label{cotanSpaceSplitting}
 T^*_{([\balpha],\,\bmu)}\mvect(M,\partial M)^* := \mvect(M,\partial M, \bmu)\, \oplus \, T^*_{\bmu}\mdens(M).
\end{equation}
The pairing between a cotangent vector $(\bu,[\bF])\in T^*_{([\balpha],\,\bmu)}\mvect(M,\partial M)^*$ and a tangent vector $([\balpha],\bxi)\in T_{([\balpha],\,\bmu)}\mvect(M,\partial M)^*$ is given by
$$\langle(\bu,[\bF]),([\balpha],\bxi)\rangle := \langle [\balpha],\bu\rangle + \langle [\bF],\bxi\rangle.$$

\end{definition}

Further, we define the notion of a smooth function on $\mvect(M,\partial M)^*$. Roughly speaking, a function is differentiable if its differential is a smooth section of $T^*\mvect(M,\partial M)^*$.

\begin{definition}\label{def:smooth_fnc}
A function $\F \colon \mvect(M,\partial M)^* \to \R$ is \textit{smooth} if there exists a smooth section $\delta \F$ of $T^*\mvect(M,\partial M)^*$
such that for any smooth curve $\left([\balpha](t), \bmu(t)\right)$ in $\mvect(M,\partial M)^*$ one has
$$\frac{d}{dt}\F\left([\balpha](t), \bmu(t)\right)= \left\langle  \delta \F\left([\balpha](t), \bmu(t)\right),\left(\frac{d}{dt} [\balpha](t), \frac{d}{dt}\bmu(t)  \right) \right\rangle\,.$$
\end{definition}

\begin{remark}
Using splitting \eqref{cotanSpaceSplitting}, we may decompose $\delta \F$ into a fiber part and a base part: 
$$\delta \F\left({[\balpha]}, \bmu\vphantom{}\right) = \left( {\delta^F\F}\left({[\balpha]}, \bmu\vphantom{}\right), {\delta^B  \F}\left(\vphantom{}{[\balpha]}, \bmu\right) \right),$$
where ${\delta^F\F}\left({[\balpha]}, \bmu\right)\in \mvect(M, \partial M, \bmu)$ and ${\delta^B \F}\left({[\balpha]}, \bmu\right) \in T^*_{\bmu}\mdens(M) = C^\infty_0(M)^n/\delta(C^\infty_0(M))$.
\end{remark}  

Now we are ready to derive the Poisson structure on $\mvect(M,\partial M)^*$ corresponding to the Lie algebroid structure of $\mvect(M,\partial M)$.

\begin{proposition}\label{prop:poisson_bracket_fluids}

The Poisson bracket of every two smooth functions $\F_1,\F_2:\mvect(M,\partial M)^*\to \R$ reads
$$\{\F_1,\F_2\} = \P(\delta\F_1,\delta \F_2),$$
where the Poisson tensor $\P$ is given as follows. For every two cotangent vectors $(\bu, [\bF]), (\bv, [\bg])\in T^*_{([\balpha],\,\bmu)}\mvect(M,\partial M)^*$ we have
\begin{equation*}
\P_{([\balpha], \,\bmu)}\left((\bu, [\bF]), (\bv, [\bg]) \right) = \sum_{j=1}^n\int_M \left( -d \alpha_j(u_j, v_j) + \L_{u_j}g_j - \L_{v_j}f_j\right)\mu_j,
\end{equation*}
where $\balpha \in \mo(M,\partial M)$ is an arbitrary representative of the coset $[\balpha]$.

\end{proposition}

The proof of the above proposition is identical to that of Theorem 3.16 in \cite{IzKh2023}. For the sake of completeness, we reproduce it in Appendix \ref{app:groupoids}.

\begin{remark}\label{rmk:weak_poisson}
Notice that not every smooth function $\F:\mvect(M,\partial M)^*\to \R$ admits a well-defined Hamiltonian vector field $X_{\F}$ with respect to this Poisson structure. In other words, the Poisson tensor $\P$ does not induce a globally defined Hamiltonian operator 
$$\P^\sharp_{([\balpha],\, \bmu)}:T^*_{([\balpha],\, \bmu)}\mvect(M,\partial M)^*\to T_{([\balpha],\, \bmu)}\mvect(M,\partial M)^*$$ 
in the usual sense. Indeed, for a general cotangent vector $(\bu,[\bF])\in T^*_{([\balpha],\bmu)}\mvect(M,\partial M)^*$, the linear continuous functional
\begin{equation}\label{eq:pois_functional}
(\bv,[\bg])\longmapsto \P_{([\balpha],\bmu)}((\bu,[\bF]),(\bv,[\bg]))
\end{equation}
may not be represented by evaluation against any tangent vector in $T_{([\balpha], \bmu)}\mvect(M,\partial M)^*$. This will become evident during the proof of Theorem \ref{thm:bidual_representation} below.
\end{remark}

\begin{theorem}\label{thm:bidual_representation}

Let $[\balpha]\in \mvect(M,\partial M, \bmu)^*$ and $(\bu, [\bF])\in T^*_{([\balpha],\, \bmu)}\mvect(M,\partial M)^*$. Then the linear continuous functional $\ell: T^*_{([\balpha],\, \bmu)}\mvect(M,\partial M)^*\to \R$,
$$\ell(\bv,[\bg])=\P_{([\balpha],\bmu)}((\bu,[\bF]),(\bv,[\bg])),$$
is represented by evaluation against some tangent vector in $T_{([\balpha],\, \bmu)}\mvect(M,\partial M)^*$ if and only if $i_{\bu}\, d\balpha+d\bF\in \mo(M,\partial M)$ for some representatives $\balpha$ and $\bF$ of $[\balpha]$ and $[\bF]$ respectively. In this case, we have 
$$\ell(\bv, [\bg]) = \langle (\bv, [\bg]),(-[i_{\bu}d \balpha + d\bF], -\L_\bu \bmu)\rangle.$$

\end{theorem}

\proof

Let $(\bu,[\bF]), (\bv,[\bg])\in T^*_{([\balpha],\, \bmu)}\mvect(M,\partial M)^*$ and compute
\begin{align*}
 \left\langle (\bv, [\bg]) ,  \P_{([\balpha],\,\bmu)}^\sharp(\bu, [\bF])\right\rangle &=  \P_{([\balpha],\,\bmu)}\left((\bu, [\bF]), (\bv, [\bg])\right) \\
 & = \sum\nolimits_{j=1}^n\int_M \left( -d \alpha_j(u_j, v_j) + \L_{u_j}g_j - \L_{v_j}f_j\right)\mu_j \\
 & = - \sum\nolimits_{j=1}^n\int_M \left( i_{v_j}(i_{u_j}d \alpha_j)+ \L_{v_j}f_j\right)\mu_j + \langle [\bg], - \L_\bu \bmu \rangle.
\end{align*}
Notice that the last line of computation coincides with the dual pairing 
$$\langle (\bv, [\bg]),(-[i_{\bu}d \balpha + d\bF], -\L_\bu \bmu)\rangle$$ 
if and only if $i_{\bu}d \balpha + d\bF\in \mo(M,\partial M)$. Also, we observe that this condition is independent of the chosen representatives of $[\balpha]$ and $[\bF]$.

\proofend

In light of Theorem \ref{thm:bidual_representation}, we have the following definition.

\begin{definition}
We define the \emph{domain subbundle} $\D\subset T^*\mvect(M,\partial M)^*$ as the vector bundle over $\mvect(M,\partial M)^*$ whose fiber over some $([\balpha],\bmu)$ is 
$$\D_{([\balpha],\,\bmu)} = \left\{(\bu,[\bF])\in T_{[\balpha], \bmu}^*\mvect(M,\partial M)^*:\ i_{\bu}\, d\balpha+d\bF\in \mo(M,\partial M)\right\}.$$
\end{definition}

\begin{remark}
Notice that each fiber $\D_{([\balpha],\, \bmu)}$ is dense in $T^*_{([\balpha],\,\bmu)}\mvect(M,\partial M)^*$ with respect to the weak topology induced by the dual pairing. Indeed, the boundary conditions defining $\mathcal D$ can be satisfied by arbitrarily small $L^2$-perturbations of the functions $f_j$ near the boundary.
\end{remark}

\begin{corollary}\label{cor:Ham_operator}
The domain subbundle $\D$ is the largest subbundle of $T^*\mvect(M,\partial M)^*$ over which the Poisson tensor $\P$ induces a well-defined Hamiltonian operator $\P^\sharp$. In particular, we have
\begin{equation}\label{HamOperator}
\P^\sharp_{([\balpha],\,\bmu)}(\bu, [\bF]) = (-[i_{\bu}d \balpha + d\bF], -\L_\bu \bmu)\,
\end{equation}
for every $(\bu,[\bF])\in \D_{([\balpha],\, \bmu)}$.
\end{corollary}

\begin{corollary}\label{cor:ham_field}
A smooth function $\F:\mvect(M,\partial M)^*\to \R$ admits a well-defined Hamiltonian vector field on $\mvect(M,\partial M)^*$, denoted $X_\F$, if and only if 
$$\delta \F([\balpha],\bmu)\in \D_{([\balpha],\bmu)}$$
for each $([\balpha],\bmu)\in \mvect(M,\partial M)^*$. In this case we have $X_\F = \P^\sharp(\delta \F)$.
\end{corollary}

\begin{remark}
The above considerations show that the smooth tensor $\P$ defines a \emph{partial (or weak) Poisson structure} on the infinite-dimensional manifold $\mvect(M,\partial M)^*$. Similar cases were presented in \cite{weakPoisson} (and references therein), which also provides a detailed overview of weak Poisson structures in the Banach and convenient settings.
\end{remark}

\subsection{Geodesic and Hamiltonian formulations of the multiphase Euler equations with phasewise impermeability}\label{sec:dynamics_fluids}

Let $g$ be a smooth Riemannian metric on $M$ whose associated volume form is $\vol$. Define the following vector bundle metric $\metric_{L^2}$ on the Lie algebroid $\mvect(M,\partial M)$: for $\bu, \bv \in \mvect(M,\partial M, \bmu)$, one has
\begin{equation}\label{eq:metric}
\langle \bu, \bv \rangle_{L^2} := \sum_{j=1}^n \int_M g(u_j, v_j) \mu_j.
\end{equation}

\begin{proposition}\label{prop:inertia_fluid}
The metric $\metric_{L^2}$ is associated to an inertia operator $\I$ on $\mvect(M,\partial M)$ that takes values in $\mvect(M,\partial M)^*$. For $\bu\in \mvect(M,\partial M,\bmu)$, we have $\I(\bu) = [\bu^\flat]$, where 
$$\bu^\flat := (u_1^\flat, \dots, u_n^\flat),$$ 
$u_j^\flat$ denotes the $1$-form dual to the vector field $u_j$ with respect to the Riemannian metric $g$, and $[\bu^\flat]$ stands for the coset of $\bu^\flat$ in $ \mo(M,\partial M) \, / \, \delta(dC^\infty(M))$.
\end{proposition}

\proof

First we notice that for each $\bu\in\mvect(M,\partial M,\bmu)$ we have $\bu^\flat\in \mo(M,\partial M)$. Also, notice that for each $\bu ,\bv \in \mvect(M,\partial M, \bmu)$ it holds 
$$\langle \I(\bu), \bv \rangle = \langle [\bu^\flat], \bv\rangle = \sum\limits_{j=1}^n \int_M (i_{v_j} u_j^\flat) \,\mu_j\, = \sum\limits_{j=1}^n \int_M g(u_j, v_j) \mu_j = \langle \bu, \bv \rangle_{L^2}.$$
Then $\I$ is positive definite and symmetric with respect to the pairing between $\mvect(M,\partial M)^*$ and $\mvect(M,\partial M)$.

To conclude, we claim that $\I$ is invertible. It suffices to prove that, for each $\balpha\in \mo(M,\partial M)$, the equation $[\bu^\flat] = [\balpha]$ admits a unique solution $\bu \in \mvect(M,\partial M, \bmu)$. This follows from Remark \ref{rmk:coclosed_unique}; explicitly, we have 
$$\I^{-1}([\balpha]) = \balpha^\sharp,$$ 
where $\balpha$ is the unique representative of $[\balpha]$ satisfying condition \eqref{eq:cc_repr}.

\proofend

Since $\I$ is invertible, it induces a dual metric on $\mvect(M,\partial M)^*$. We consider the Euler-Arnold Hamiltonian:
\begin{equation}\label{eq:kin_ham}
\H\left([\balpha], \bmu\right) := \frac{1}{2} \sum\limits_{j=1}^n \int_M g(\alpha_{j}^\sharp, \alpha_{j}^\sharp)\, \mu_j,
\end{equation}
where $\balpha \in [\balpha]$ is the unique representative satisfying \eqref{eq:cc_repr}.

\begin{remark}\label{rmk:ham_fnc}

The function $\H$ is smooth according to Definition \ref{def:smooth_fnc}. Indeed, a direct computation (see proof of Theorem \ref{thm:Main} below) shows that
$$\delta \H ([\balpha], \bmu) = \left(\bu, \left[\tfrac{1}{2}|\bu|^2_g\right]\right)\in T_{([\balpha],\bmu)}^*\mvect(M,\partial M)^*\,,$$
where $\bu = \I^{-1}([\balpha])$ and $|\bu|^2_g:= (|u_1|^2_g,\ldots, |u_n|^2_g)$. However, $\H$ may not admit an associated Hamiltonian vector field on $\mvect(M,\partial M)^*$ with respect to its Poisson structure. Its existence is strongly related to the geometry of the boundary $\partial M$.

\end{remark}

\begin{theorem}\label{thm:Main}

Assume that $\partial M$ is a totally geodesic hypersurface of $M$. Then the smooth function $\H$ admits a well-defined Hamiltonian vector field on $\mvect(M,\partial M)^*$. Moreover, the Hamiltonian equation on $\mvect(M,\partial M)^*$ with respect to its natural Poisson structure and the function $\H$ reads
\begin{subnumcases}{\label{twoPhaseEulerCosets}}
\partial_t [\balpha] + \left[i_\bu d \balpha + \tfrac{1}{2}d i_\bu\balpha\right]  =0\,,\label{twoPhaseEulerCosets1}\\
\partial_t \bmu + \L_\bu \bmu = 0\,, \label{twoPhaseEulerCosets2}
\end{subnumcases}
where $\balpha \in [\balpha]\in \mvect(M,\partial M,\bmu)^*$ is the unique representative satisfying \eqref{eq:cc_repr} and $\bu := \balpha^\sharp = \I^{-1}([\balpha])$.

\end{theorem}

\begin{remark}

Notice that the system of equations \eqref{twoPhaseEulerCosets} coincides with the groupoid Euler-Arnold equations on $\mvect(M,\partial M)^*$ corresponding to the metric $\metric_{L^2}$ as defined in Appendix \ref{app:eul_arn_eqs}.

\end{remark}

\begin{lemma}\label{lem:tot_geod}

Let $(M,g)$ be an oriented Riemannian manifold with a nonempty boundary $\partial M$ and let $\nabla$ denote the Levi-Civita connection associated to $g$. If $\partial M$ is a totally geodesic hypersurface of $M$, then the vector field $\nabla_u u$ is tangent to $\partial M$ for every $u\in \vect(M)$ that is tangent to $\partial M$.

\end{lemma}

\proof

Let $\Pi$ denote the scalar second fundamental form of $\partial M$ computed with respect to the outward-pointing normal field $N$ defined on $\partial M$. Also, let $u$ be a vector field that is tangent to $\partial M$. The Gauss formula for a hypersurface in $M$ yields
$$g(\nabla_u u, N)|_{\partial M} = \Pi(u|_{\partial M},u|_{\partial M}).$$
Thus, if $\partial M$ is totally geodesic in $M$ (meaning that $\Pi\equiv 0$), we get $g(\nabla_u u,N)|_{\partial M} \equiv 0$.

\proofend

\proof[Proof of Theorem \ref{thm:Main}]

First, we show that $\H$ is smooth according to Definition \ref{def:smooth_fnc}. Let $([\balpha](s),\bmu(s))$ be a smooth curve in $\mvect(M,\partial M)^*$ with $[\balpha](0) = [\balpha]$ and $\bmu(0) = \bmu$. Let also $\balpha(s)\in [\balpha](s)$ be the representative satisfying \eqref{eq:cc_repr}. Then
\begin{equation*}
  \begin{split}
     \left.\frac{d}{ds}\right|_{s=0}\!\! \H([\balpha](s),\bmu(s)) & = \frac12 \left.\frac{d}{ds}\right|_{s=0} \sum_{j=1}^n \int_M g(\alpha_j(s)^\sharp,\alpha_j(s)^\sharp)\, \mu_j(s) \\
       & = \left\langle \balpha^\sharp, \left.\frac{d}{ds}\right|_{s=0}\!\! [\balpha](s)\right\rangle + \frac12 \sum_{j=1}^n \int_M g(\alpha_j^\sharp,\alpha_j^\sharp)  \left.\frac{d}{ds}\right|_{s=0}\!\! \mu_j(s) \\
       & = \left\langle \left(\bu, \left[\frac12 |\bu|_g^2\right]\right), \left.\frac{d}{ds}\right|_{s=0}\!\! ([\balpha](s),\bmu(s))\right\rangle,
  \end{split}
\end{equation*}
where $\bu=\I^{-1}([\balpha])\in \mvect(M,\partial M,\bmu)$. Therefore $\H$ is smooth and
$$\delta^F\H([\balpha],\bmu) = \bu,\quad \delta^B\H([\balpha],\bmu) = \left[\tfrac12|\bu|^2_g\right].$$
Next, by Corollary \ref{cor:ham_field}, it is enough to check that $\delta \H$ is a section of the domain subbundle $\D$ and apply the Hamiltonian operator. By definition, this holds if and only if
\begin{equation}\label{eq:normal_condition}
\left((i_{u_j}du_j^\flat) + \tfrac12 d|u_j|^2_{g}\right)(N) = \left((i_{u_i}du_i^\flat) + \tfrac12 d|u_i|^2_{g}\right)(N)
\end{equation}
on $\partial M$ for all $i,j=1,\ldots,n$ and $\bu\in \mvect(M,\partial M)$. Recall that, for $u\in \vect(M)$, we have the identity $i_u du^\flat + \tfrac12 d|u|^2_g = \L_u u^\flat - \tfrac12 d|u|^2_g$. Moreover, by taking the metric dual and applying the formula $(\L_u u^\flat - \tfrac{1}{2}d|u|^2_g)^\sharp = \nabla_u u$, equation \eqref{eq:normal_condition} becomes 
\begin{equation}\label{eq:normal_condition2}
g(\nabla_{u_j}u_j,N) = g(\nabla_{u_i}u_i,N)
\end{equation}
on $\partial M$ for all $i,j$. If $\partial M$ is totally geodesic in $M$, then \eqref{eq:normal_condition2} holds by Lemma \ref{lem:tot_geod}.

\proofend

\begin{theorem}\label{thm:Main2}

Under the same assumptions as in Theorem \ref{thm:Main}, equations \eqref{twoPhaseEulerCosets} can be rewritten in terms of the multiphase fluid velocity $\bu = \I^{-1}([\balpha])$ and the multiphase density function $\brho := \bmu/\vol$ as 
\begin{subnumcases}{\label{twoPhaseEuler2}}
\partial_t (\rho_ju_j) + \div(\rho_j u_j\otimes u_j) + \rho_j \nabla p = 0,{\label{twoPhaseEuler21}} \\ 
\partial_t \rho_j + \div (\rho_j u_j) = 0, {\label{twoPhaseEuler22}}\\
\div\left(\sum\nolimits_{j=1}^n\rho_ju_j\right) = 0, {\label{twoPhaseEuler23}} \\
u_j|_{\partial M}\in T\partial M. {\label{twoPhaseEuler24}}
\end{subnumcases}
where the pressure function $p \in C^\infty(M)$ is common for all phases. Moreover, $p$ is determined uniquely up to an additive constant by equations \eqref{twoPhaseEuler2}.

Equivalently, equations \eqref{twoPhaseEuler2} describe the velocity along a geodesic for the $L^2$-metric on source fibers of the groupoid $\mdiff(M,\partial M)$.

\end{theorem}

\begin{remark}
Notice that the system of equations and constraints described in Theorem \ref{thm:Main2} corresponds to the multiphase flow equations \eqref{multiphase_flow_intro} together with the phasewise impermeability condition \eqref{twoPhaseEuler24}. Such equations also arise as the equations of motion for homogenized vortex sheets in compact domains with boundary \cite{Br1997}.
\end{remark}

\proof[Proof of Theorem \ref{thm:Main2}]

Notice that equations \eqref{twoPhaseEuler23} and \eqref{twoPhaseEuler24} are the defining conditions of the fiber $\mvect(M,\partial M, \bmu)$, while equation \eqref{twoPhaseEuler22} follows immediately from \eqref{twoPhaseEulerCosets2}, as
$$(\partial_t \rho_j) \vol = \partial_t\mu_j = -\L_{u_j}\mu_j = - \div(\rho_j u_j)\, \vol,$$
so it suffices to derive \eqref{twoPhaseEuler21}. Equation \eqref{twoPhaseEulerCosets1} rewrites as
$$\partial_t \alpha_j + \L_{u_j} \alpha_j   - \frac{1}{2}d\, i_{u_j}\alpha_j = df\,,$$
where $\balpha \in [\balpha]$ is the unique representative satisfying \eqref{eq:cc_repr} and $f \in C^\infty(M)$ does not depend on $j$.
Taking the metric dual vector field and applying the formula $(\L_u u^\flat - \frac{1}{2} d|u|^2_{g})^\sharp = \nabla_u u$, we get
\begin{equation}\label{twoPhaseEulerDgrad}
 \partial_t u_j + \nabla_{u_j}u_j = -\nabla p
\end{equation}
for all $j=1,\ldots,n$, where $p:= -f$. Next, by applying \eqref{twoPhaseEuler22} and the Leibniz rule, we may rewrite \eqref{twoPhaseEulerDgrad} as 
\begin{equation}\label{mult_eqs1}
\partial_t(\rho_ju_j) + \div(\rho_ju_j) u_j + \rho_j\nabla_{u_j}u_j +\rho_j\nabla p = 0.
\end{equation}
We notice that \eqref{mult_eqs1} coincides with \eqref{twoPhaseEuler21} after applying the identity $\div(v\,\otimes u) = \div\!(v) u + \nabla_v u$.
 
It remains to show that the pressure $p$ can be expressed in terms of velocity fields $u_j$ and density functions $\rho_j$. By summing over $j$ and taking the divergence in formula \eqref{mult_eqs1}, we get
\begin{equation*}
\begin{split}
-\Delta p = \div\left(-\sum\nolimits_{j=1}^n\rho_j \nabla p\right) &= \div \left(\sum\nolimits_{j=1}^n (\partial_t(\rho_j u_j) + \div (\rho_j u_j) u_j + \rho_j \nabla_{u_j}u_j)\right)\\
& = \div \left(\sum\nolimits_{j=1}^n (\div (\rho_j u_j) u_j + \rho_j \nabla_{u_j}u_j)\right).
\end{split}
\end{equation*}
For every $j=1,\ldots, n$, the above equation is naturally supplemented by the homogeneous Neumann boundary condition
\begin{equation*}
g(\nabla p, N)|_{\partial M} = -\frac{1}{\rho_j}g(\partial_t(\rho_ju_j) + \div(\rho_ju_j) u_j + \rho_j\nabla_{u_j}u_j,N)|_{\partial M}= - g(\nabla_{u_j}u_j,N)|_{\partial M} = 0,
\end{equation*}
where the last equality is yielded by Lemma \ref{lem:tot_geod} provided that $\partial M$ is totally geodesic in $M$. Notice that the compatibility condition for the Neumann problem is satisfied after applying the divergence theorem, as both $u_j$ and $\nabla_{u_j}u_j$ are tangent to $\partial M$.

\proofend

\newpage 

\section{Geometry of the multiphase Euler equations with alternative boundary conditions}\label{sec:oth_cond}

In general, if $\partial M$ is not totally geodesic in $(M,g)$, assuming that the boundary is impermeable to each phase of the fluid may overdetermine the multiphase Euler equations, i.e. there may not exist a common pressure field $\nabla p$. 
Indeed, we recall from the proof of Theorem \ref{thm:Main2} that the Neumann boundary condition for the pressure imposed by the $j$-th phase is
$$g(\nabla p,N)=-g(\nabla_{u_j}u_j,N) \quad \mbox{on } \partial M.$$
Hence, a necessary condition for the existence of a common pressure field is that the functions $g(\nabla_{u_j}u_j,N)$ coincide on $\partial M$ for all $j=1,\ldots, n$. When $\partial M$ is totally geodesic, this condition holds by Lemma \ref{lem:tot_geod}, but it may fail in the general case.

\begin{remark}
  The failure of this necessary condition has a very natural geometric interpretation: the Euler-Arnold Hamiltonian $\H$ admits a Hamiltonian vector field that is no longer defined on the whole $\mvect(M,\partial M)^*$.
\end{remark}

\subsection{The coherent impermeability condition}\label{sec:coherent_impermeability}

Let $(M,g)$ be a compact connected oriented Riemannian manifold with nonempty boundary $\partial M$, endowed with the Riemannian volume form $\vol$. Assume that $M$ is filled by a multiphase fluid satisfying the \emph{coherent impermeability condition} at the boundary: the motions of all phases of the fluid agree along $\partial M$ and are tangent to it.

\begin{definition}

Let $\mdiff_{\Delta}(M,\partial M)$ be the space made of triples $(\bphi; \bmu, \bmu')\in \mdiff(M,\partial M)$ such that
$\phi_j|_{\partial M} = \phi_i|_{\partial M},$
for $i,j=1,\ldots, n$. This is the arrow manifold of a Lie-Fr\'echet subgroupoid of $\mdiff(M,\partial M)$ over the same base $\mdens(M)$.

\end{definition} 

Each source fiber of $\mdiff_\Delta(M,\partial M)\tto \mdens(M)$ can be viewed as the configuration space of the multiphase fluid satisfying the coherent impermeability condition filling $M$.

\begin{remark} 
Notice that the coherent impermeability condition imposes no additional constraints on the densities of the different phases. They remain free to evolve subject only to the conditions defining $\mdens(M)$ (see Definition \ref{def:multiphase_density}).
\end{remark}

\begin{remark}
The groupoid $\mdiff_\Delta(M,\partial M)\rightrightarrows \mdens(M)$ is transitive: a variation of Moser's theorem for manifolds with boundary guarantees that for every two volume forms $\mu,\mu'$ such that $\int_M\mu = \int_M \mu'$ there exists a diffeomorphism $\phi:M\to M$ such that $\phi_*\mu = \mu'$ and $\phi|_{\partial M} = \id_{\partial M}$.
\end{remark}

In what follows, we adapt the constructions of Section \ref{sec:kinematics_fluids} to the subgroupoid $\mdiff_\Delta(M,\partial M)$.

\begin{proposition}

The Lie algebroid $\mvect_\Delta(M,\partial M)\to \mdens(M)$ corresponding to $\mdiff_\Delta(M,\partial M)$ is as follows. 
\begin{enumerate}
\item The fiber $\mvect_\Delta(M,\partial M,\bmu)$ over $\bmu\in\mdens(M)$ is made of multiphase fields $\bu = (u_1,\ldots, u_n)\in \mvect(M,\partial M,\bmu)$ such that 
    $$u_i|_{\partial M} = u_j|_{\partial M}\in T\partial M$$ 
for all $i,j=1,\ldots, n$. (In other words, the velocity field of each phase of the fluid must agree with the others at $\partial M$.)
\item The anchor map and the bracket on smooth sections have the same expression as the corresponding objects on $\mvect(M,\partial M)$ (see parts 2 and 3 of Proposition \ref{prop:associated_algebroid}).
\end{enumerate}

\end{proposition}

\proof

First notice that, since $\mdiff_\Delta(M,\partial M)$ is a Lie subgroupoid of $\mdiff(M,\partial M)$, its associated Lie algebroid will be a Lie subalgebroid of $\mvect(M,\partial M)\to \mdens(M)$. Thus, part 2 of the claim follows.

We show part 1. Fix $\bmu\in \mdens(M)$ and let $\bphi(t) = (\phi_1(t),\ldots,\phi_n(t))$ be a smooth curve in the source fiber $\mdiff_\Delta(M,\partial M)_\bmu$ representing some tangent vector $\bu := \frac{d}{dt}\big|_{t=0}\, \bphi(t)$. We already know that $\bu\in \mvect(M,\partial M,\bmu)$ and we observe
$$u_j(x) = \frac{d}{dt}\Big|_{t=0}\phi_j(x,t) = \frac{d}{dt}\Big|_{t=0}\phi_i(x,t) = u_i(x)$$
for all $x\in \partial M$ and all $i,j = 1,\ldots, n$.
Conversely, given any $n$-tuple of vector fields $\bu = (u_1,\ldots, u_n)$ in $\mvect_\Delta(M,\partial M, \bmu)$, we construct the curve $\bphi(t) = (\Phi_t^{u_1},\ldots, \Phi_t^{u_n})$ where $\Phi_t^v:M\to M$ denotes the flow at time $t$ of $v\in \vect(M)$ such that $\Phi_0^v = \id_M$. Notice that $\bphi(t)\in \mdiff_\Delta(M,\partial M)_\bmu$, $\bphi(0) = (\id_M,\ldots, \id_M)$ and $\tfrac{d}{dt}\big|_{t=0}\bphi(t) = \bu$.

\proofend

\begin{definition}

We define the \emph{smooth dual bundle} to the Lie algebroid $\mvect_\Delta(M,\partial M)$, denoted $\mvect_\Delta(M,\partial M)^*\to \mdens(M)$, to be the topologically trivial bundle over $\mdens(M)$ whose fiber is the quotient 
$$\mo_\Delta(M,\partial M)\,/\, \delta(dC^\infty(M))\,,$$
where $\mo_\Delta(M,\partial M)\subset \mo(M,\partial M)$ is the space of $n$-tuples $\balpha = (\alpha_1,\ldots, \alpha_n)\in \Omega^1(M)^n$ such that $\alpha_j|_x = \alpha_i|_x$ for all $x\in \partial M$, $i,j=1,\ldots, n$, and $\delta$ is the diagonal embedding $\alpha\mapsto (\alpha,\ldots, \alpha)$. The pairing between a coset $[\balpha]\in \mvect_\Delta(M,\partial M,\bmu)^*$ and a multiphase field $\bu\in \mvect_\Delta(M,\partial M,\bmu)$ is as before.

\end{definition}

\begin{remark}[= Corollary \ref{cor:h_dec_restricted}]\label{rmk:cc_repr_restricted}
For each $\bmu\in \mdens(M)$, every $\balpha\in \mo_\Delta(M,\partial M)$ decomposes uniquely as
$$\balpha = \balpha_{cc} + \delta(df),$$
where $\balpha_{cc}$ is such that $\balpha_{cc}^\sharp\in \mvect_\Delta(M,\partial M, \bmu)$ and $f\in C^\infty(M)$.
\end{remark}

\begin{remark}
For any fixed multiphase density $\bmu\in \mdens(M)$, one can prove that each coset $[\balpha]\in \mo_\Delta(M,\partial M)\,/\, \delta(dC^\infty(M))$ admits a unique representative $\balpha$ such that
\begin{equation}\label{eq:cc_repr2}
\balpha^\sharp\in \mvect_\Delta(M,\partial M,\bmu).
\end{equation}
\end{remark}

\begin{remark}

Since the bundle $\mvect_\Delta(M,\partial M)^*\to \mdens(M)$ is trivial, it admits a natural description of its tangent and smooth cotangent spaces as 
$$\begin{aligned}
T_{([\balpha],\, \bmu)}\mvect_\Delta(M,\partial M)^* &= \mvect_\Delta(M,\partial M, \bmu)^* \oplus T_\bmu\mdens(M),\\
T_{([\balpha],\, \bmu)}^*\mvect_\Delta(M,\partial M)^* &:= \mvect_\Delta(M,\partial M, \bmu) \oplus T_\bmu^*\mdens(M),
\end{aligned}$$
where the dual pairing is given by the sum of the pairings of the factors.

\end{remark}

Recall that, since $\mvect_\Delta(M,\partial M)$ is a Lie subalgebroid of $\mvect(M,\partial M)$, the Lie algebroid brackets on their sections have the same formal expression. Consequently, the (partial) Poisson bracket on $\mvect_\Delta(M,\partial M)^*$ induced by the Lie algebroid structure of $\mvect_\Delta(M,\partial M)$ is given by the same formal expression as in Proposition \ref{prop:poisson_bracket_fluids}.

\begin{remark}\label{rmk:ham_field2}
As in the case of $\mvect(M,\partial M)^*$, a smooth function $\F:\mvect_\Delta(M,\partial M)^*\to\R$ need not admit a well-defined Hamiltonian vector field. Such a vector field exists if and only if the differential $\delta\F$ is a section of the domain subbundle $\D_\Delta$ over $\mvect_\Delta(M,\partial M)^*$, whose fiber at $([\balpha],\bmu)$ is given by
$$\left\{ (\bu,[\bF])\in \mvect_\Delta(M,\partial M,\bmu)\oplus T_\bmu^*\mdens(M): \ i_\bu\,d\balpha+d\bF\in\mo_\Delta(M,\partial M) \right\}.$$
In this case, the Hamiltonian vector field is given by $X_\F=\P_\Delta^\sharp(\delta\F)$, where the Hamiltonian operator $\P_\Delta^\sharp$ is given by \eqref{HamOperator}.
\end{remark}

The metric $\metric_{L^2}$ on $\mvect(M,\partial M)$ induces a vector bundle metric on $\mvect_\Delta(M,\partial M)$, which we denote by the same symbol. The corresponding inertia operator $\I_\Delta$ is obtained by restricting the original inertia operator to $\mvect_\Delta(M,\partial M)$ and takes values in $\mvect_\Delta(M,\partial M)^*$. Then, the associated Euler-Arnold Hamiltonian $\H_\Delta:\mvect_\Delta(M,\partial M)^*\to\R$ is
$$
\H_\Delta([\balpha],\bmu)
:=\frac12\langle[\balpha],\I_\Delta^{-1}([\balpha])\rangle
=\frac12\sum_{j=1}^n\int_M g(\alpha_j^\sharp,\alpha_j^\sharp)\,\mu_j,
$$
where $\balpha$ is the unique representative of $[\balpha]$ satisfying \eqref{eq:cc_repr2}.

In contrast to Section \ref{sec:dynamics_fluids}, the following Theorem shows that $\H_\Delta$ admits a well-defined Hamiltonian vector field on $\mvect_\Delta(M,\partial M)^*$ regardless of the geometry of $\partial M$.

\begin{theorem}\label{thm:Main3}
The function $\H_\Delta$ is smooth and admits a well-defined Hamiltonian vector field with respect to the Poisson structure of $\mvect_\Delta(M,\partial M)^*$. Moreover, the associated Hamiltonian equation reads
\begin{equation}\label{eq:dual_equations}
\begin{cases}
\partial_t [\balpha] + \left[i_\bu d \balpha + \frac{1}{2}d\, i_\bu\balpha\right]  =0\,,\\
\partial_t \bmu + \L_\bu \bmu = 0\,,
\end{cases}
\end{equation}
where $\balpha\in [\balpha]$ is the unique representative satisfying \eqref{eq:cc_repr2} and $\bu:=\balpha^\sharp\in \mvect_\Delta(M,\partial M,\bmu)$.
\end{theorem}

\begin{remark}

Notice that the Hamiltonian equation \eqref{eq:dual_equations} is the algebroid Euler-Arnold equation on $\mvect_\Delta(M,\partial M)^*$ associated to the metric $\metric_{L^2}$.

\end{remark}

\proof[Proof of Theorem \ref{thm:Main3}]

A direct computation similar to the one in the proof of Theorem \ref{thm:Main} shows that the differential of $\H_\Delta$ is represented by the section
$$\delta\H_\Delta([\balpha],\bmu) = (\bu, [\tfrac{1}{2}|\bu|_g^2])\in T^*_{([\balpha],\bmu)}\mvect_\Delta(M,\partial M)^*.$$
By Remark \ref{rmk:ham_field2}, $\H_\Delta$ admits a Hamiltonian vector field if and only if $i_{\bu}d\bu^\flat + \tfrac12 d|\bu|^2_g\in \mo_\Delta(M,\partial M)$ for each $\bu\in \mvect_\Delta(M,\partial M)$. Equivalently, we claim that for each fixed $(u_1,\ldots, u_n)\in \mvect_\Delta(M,\partial M)$ and $x\in \partial M$ we have
\begin{equation}\label{eq:equality_condition}
i_{u_j} du_j^\flat + \tfrac12 d|u_j|_g^2 = i_{u_i} du_i^\flat + \tfrac12 d|u_i|_g^2 \quad \mbox{on } \partial M,
\end{equation}
for every $i,j = 1,\ldots, n$. We recall that, for $u\in \vect(M)$, we have $i_u du^\flat + \frac12 d|u|^2_g = \L_u u^\flat - \frac12 d|u|^2_g$. Moreover, by taking the metric dual and applying the formula $(\L_u u^\flat - \frac{1}{2}d|u|^2_g)^\sharp = \nabla_u u$, condition \eqref{eq:equality_condition} becomes 
\begin{equation*}
\nabla_{u_j} u_j = \nabla_{u_i} u_i \quad \mbox{on } \partial M
\end{equation*}
for every $i,j=1,\ldots, n$. Then, if we let $\bar u:= u_i|_{\partial M} = u_j|_{\partial M}\in T\partial M$ for all $i,j$, the Gauss formula for a hypersurface in $M$ shows
$$\nabla_{u_j}u_j|_{\partial M} = \nabla^{\partial M}_{\bar u} \bar u + \Pi(\bar u,\bar u) N = \nabla_{u_i}u_i|_{\partial M},$$
where $\nabla^{\partial M}$ is the induced covariant derivative on $\partial M$ and $\Pi$ is the scalar second fundamental form of the boundary with respect to the normal field $N$.
Equations \eqref{eq:dual_equations} follow by applying the Hamiltonian operator $\P^\sharp_\Delta$.

\proofend

An argument analogous to that in the proof of Theorem \ref{thm:Main2} yields the following corollary.

\begin{corollary}\label{thm:Main4}

Equations \eqref{eq:dual_equations} may be rewritten in terms of the multiphase velocity $\bu = \I_\Delta^{-1}([\balpha])$ and the multiphase density function $\brho := \bmu/ \vol$ of the fluid as the multiphase Euler equations with coherent impermeability:
\begin{equation}\label{eq:algebroid_equations}
\begin{cases}
\partial_t (\rho_j u_j) + \div(\rho_j u_j\otimes u_j) + \rho_j \nabla p = 0, \\ 
\partial_t \rho_j +\div(\rho_j u_j) = 0,\\
\div\left(\sum_{j=1}^n\rho_ju_j\right) = 0,\\
u_j|_{\partial M} = u_i|_{\partial M}\in T\partial M,
\end{cases}
\end{equation}
where the pressure function $p\in C^\infty(M)$ is common for all $i,j = 1,\ldots, n$.

\end{corollary}

The pressure function $p$ is completely determined by the phase velocities $u_j$ and densities $\rho_j$ only. It is the unique solution, up to an additive constant, of the Neumann boundary value problem
\begin{equation}\label{eq:pressure_restricted}
  \begin{cases}
    -\Delta p = \div \left(\sum\nolimits_{j=1}^n \div(\rho_ju_j\otimes u_j)\right) & \mbox{in } M,\\
    g(\nabla p, N) = -g(\nabla_{u_j}u_j,N) & \mbox{on } \partial M,
  \end{cases}
\end{equation}
where $N$ denotes the outward-pointing unit normal vector field defined on $\partial M$. Notice that the Neumann boundary condition is independent of $j=1,\ldots,n$. Indeed, as in the proof of Theorem \ref{thm:Main3}, since all phases velocities agree on $\partial M$, i.e. $u_j|_{\partial M} = u_i|_{\partial M}\in T\partial M$, the Gauss formula implies that $\nabla_{u_j}u_j|_{\partial M}=\nabla_{u_i}u_i|_{\partial M}$ for all $i,j =1,\ldots, n$. Moreover, the compatibility condition for the Neumann problem is satisfied by the divergence theorem, as
\begin{align*}
\int_M \div \left(\sum\nolimits_{j=1}^n \div(\rho_ju_j\otimes u_j)\right) \, \vol & = \int_{\partial M} \sum\nolimits_{j=1}^n g(\div(\rho_ju_j\otimes u_j), N) \, dS \\
& = \int_{\partial M} \sum\nolimits_{j=1}^n \left(\div(\rho_ju_j)\, g(u_j,N) + \rho_jg(\nabla_{u_j}u_j,N)\right)\, dS \\
& = \int_{\partial M} \left(\sum\nolimits_{j=1}^n \rho_j\right)\, g(\nabla_{u_1}u_1,N)\, dS \\
& = \int_{\partial M} g(\nabla_{u_1}u_1,N)\, dS = \int_{\partial M} g(\nabla_{u_j} u_j,N)\, dS.
\end{align*}

\subsection{The weighted impermeability condition and its incompatibility with the groupoid framework}\label{sec:generalized_impermeability}

We recall that the classical Euler equation for an ideal fluid in a Riemannian manifold $M$ with nonempty boundary is usually supplemented by the incompressibility and impermeability conditions, i.e. $\div(u) = 0$ and $u|_{\partial M}\in T\partial M$ respectively.
 
In the multiphase setting, however, incompressibility is imposed not on the individual phase velocities, but on the weighted velocity field $\sum_{j=1}^n\rho_j u_j$. This suggests imposing an analogous condition at the boundary, leading to the following definition.

\begin{definition}
We say that a multiphase velocity field $\bu= (u_1,\ldots, u_n)$ satisfies the \emph{weighted impermeability condition} with respect to the multiphase density function $\brho = (\rho_1,\ldots, \rho_n)$ if
\begin{equation}\label{weig_imperm}
\left.\left(\sum\nolimits_{j=1}^n\rho_j u_j\right)\right|_{\partial M} \in T\partial M.
\end{equation}
\end{definition}

\begin{remark}
A possible physical interpretation of the weighted impermeability condition is the presence of chemical reactions at the boundary, allowing mass to be transferred between different phases while preserving the total mass of the fluid. In other words, individual phases may lose or gain mass through the boundary, but any loss of mass by some phases is compensated by a corresponding gain in others.
\end{remark}

\begin{remark}[= Theorem \ref{thm:mult_hh_b}]\label{rmk:helm_hodge}
For each fixed multiphase density $\bmu =(\rho_1,\ldots, \rho_n) \vol$ such that $\sum_{j=1}^n\rho_j =1$, the classical Helmholtz-Hodge decomposition for manifolds with boundary yields the orthogonal splitting
$$\vect(M)^n = \mvect_\Sigma(M, \partial M, \bmu)\oplus \delta(\grad(M))$$ 
where $\mvect_\Sigma(M, \partial M, \bmu)$ denotes the space of $n$-tuples of vector fields on $M$ satisfying the weighted incompressibility and impermeability conditions with respect to $\bmu$, while $\grad(M)$ denotes the space of gradient fields on $M$ and $\delta$ is the diagonal embedding.
\end{remark}

At least formally, the boundary condition \eqref{weig_imperm} does not seem to overdetermine the multiphase Euler equations
\begin{equation}\label{multiphase_flow}
\begin{cases}
\partial_t (\rho_ju_j) +\div(\rho_ju_j\otimes u_j) + \rho_j \nabla p = 0, \\
\partial_t \rho_j + \div(\rho_ju_j) = 0,\\
\div\left(\sum_{j=1}^n \rho_ju_j\right) = 0.
\end{cases}
\end{equation}
Indeed, since the weighted velocity field $\sum_{j=1}^n\rho_j u_j$ is divergence-free and tangent to $\partial M$, Remark \ref{rmk:helm_hodge} implies that $-\nabla p$ corresponds to the gradient component of $\sum\nolimits_{j=1}^n\div(\rho_j u_j\otimes u_j)$.

Then, one may investigate whether these equations carry a Hamiltonian structure or whether they may be described in terms of the Lie groupoid formalism developed in \cite{IzKh2023}. In general, the answer to both questions is negative. In what follows we construct explicit counterexamples.

Let $M = \mathbb{D} = \{(x,y)\in \R^2: \; x^2+y^2\le 1\}$ be the closed unit disk in $\R^2$, equipped with the Euclidean area form $dx\wedge dy$. Assume also that $\mathbb D$ is filled with a $2$-phase fluid (i.e. $n=2$).

\begin{proposition}\label{prop:non_conservation_energy}
There exist smooth time-dependent velocity fields $(u_1,u_2)$ and smooth time-dependent densities $(\rho_1, \rho_2)$ on $\mathbb{D}$ satisfying the multiphase Euler equations \eqref{multiphase_flow} and the weighted impermeability condition \eqref{weig_imperm}, whose associated kinetic energy
$$E(t) = \frac12 \sum_{j=1}^2\int_{\mathbb D} |u_j(t,x,y)|^2_g\, \rho_j(t,x,y)\, dxdy$$
is not conserved. 

As a consequence, the multiphase Euler equations, with the weighted impermeability condition, cannot be Hamiltonian with respect to the kinetic energy $E$.
\end{proposition}

\proof

Let $s(t):= \sqrt{1+t^2}$ and define
\begin{align*}
  \rho_1(t,x,y):= \frac{s(t)-t}{2s(t)},\qquad  &u_1(t,x,y):= \frac{s(t)+t}{2s(t)^2}\,(x,y),  \\
  \rho_2(t,x,y):= \frac{s(t)+t}{2s(t)},\qquad & u_2(t,x,y):= -\frac{s(t)-t}{2s(t)^2}\,(x,y).
\end{align*}
Notice that \eqref{weig_imperm} is satisfied, as $\rho_1u_1 = - \rho_2u_2 = \frac{1}{4s(t)^3}\, (x,y)$ in $\mathbb{D}$. Moreover, a direct computation shows that $(u_1,u_2;\rho_1,\rho_2)$ satisfy equations \eqref{multiphase_flow} with the common pressure function
$$p(t,x,y):= -\frac{3x^2+3y^2}{8(1+t^2)^2}.$$
Here, by computing $\rho_1|u_1|^2 + \rho_2|u_2|^2 = \frac{x^2+y^2}{4(1+t^2)^2}$, we conclude that the energy associated to this solution
$$E(t) = \frac12 \int_{\mathbb D}\frac{x^2+y^2}{4(1+t^2)^2}\, dxdy = \frac{\pi}{16(1+t^2)^2}$$
is strictly decreasing for every $t>0$.

\proofend

\begin{remark}
In the context of the Lie groupoid framework developed in the previous sections, the obstruction presented above manifests as the fact that the Lie algebroid bracket \eqref{sectionsBracket} is not closed for fields satisfying the weighted impermeability condition. Explicitly, we may define the smooth maps $S,T: \mdens(\mathbb D)\to \vect(\mathbb D)^2$,
$$S(\mu_1,\mu_2):= \left(U, -\tfrac{\mu_1}{\mu_2} U\right),\quad T(\mu_1,\mu_2):= \left(A,-\tfrac{\mu_1}{\mu_2}A\right),$$
where $U := x\partial_y$, $A := \partial_x\in \vect(\mathbb D)$. 
At $(\overline{\mu}_1,\overline{\mu}_2):= (\tfrac{1}{2},\tfrac{1}{2})\, \vol$, notice that $\#S = \#T = 0$, since both $U$ and $A$ are divergence-free. Thus, we get
$$\lbr S,T\rbr (\overline{\mu}_1,\overline{\mu}_2) = ([U,A],[-U,-A]) = (-\partial_y,-\partial_y),$$
which satisfies weighted incompressibility but not weighted impermeability with respect to $(\overline{\mu}_1,\overline{\mu}_2)$, as $-\tfrac{1}{2}\partial_y-\tfrac{1}{2}\partial_y = -\partial_y$ is divergence-free but not tangent to $\partial \mathbb{D}$ at $(0,1)$.
\end{remark}

\section{Generalized flows on Riemannian manifolds with boundary}\label{sec:generalized_flows}

The results obtained in the previous sections for multiphase flows naturally extend to the case of generalized flows, i.e. fluids made of (possibly) a continuum of phases. Below we adapt the most relevant definitions and statements to that setting, while the proofs are valid mutatis mutandis.

Let $M$ be a compact $m$-dimensional manifold with boundary $\partial M\neq \varnothing$ and let $\vol$ be a fixed volume form on $M$. Assume that $M$ is filled with a smooth generalized flow where each phase is indexed by a parameter $a$ which belongs to some measure space $(A,da)$ and has fixed mass $c_a>0$. Moreover, we have $\int_A c_a \,da =\int_M\vol$.

\begin{remark}
We always assume that the dependence of all objects on $a\in A$ is such that the integrals here and below are well-defined.
\end{remark}

\begin{definition}

We define the groupoid $\gdiff(M,\partial M)\tto \gdens(M)$ of \emph{volume-preserving boundary-preserving generalized diffeomorphisms} as follows.

\begin{enumerate}
  \item The base $\gdens(M)$ is made of \emph{generalized densities}, i.e. maps $\bmu:A\to \Omega^m(M)$, $a\mapsto \mu_a$, such that $\mu_a>0$ on $M$, $\int_M \mu_a = c_a$ for all $a\in A$ and $\int_A \mu_a|_x\, da = \vol|_x$ for all $x\in M$.
  \item The elements of $\gdiff(M,\partial M)$ are triples of maps $(\bphi; \bmu,\bmu')$, with $\bmu,\bmu'\in \gdens(M)$ and $\bphi: A\to \diff(M)$, $a\mapsto \phi_a$, such that $(\phi_a)_*\mu_a = \mu_a'$ and $\phi_a(\partial M) = \partial M$ for all $a\in A$.
  \item The source and target of a triple $(\bphi; \bmu,\bmu')$ are $\bmu$ and $\bmu'$ respectively. The partial multiplication on $\gdiff(M,\partial M)$ is given by
      $$(\bpsi\,;\bmu', \bmu'')(\bphi\,;\bmu, \bmu') := (\bpsi\bphi\,;\bmu, \bmu'')\,, \quad \mbox{with }\; \bpsi\bphi: a\mapsto \psi_a\circ \phi_a.$$
\end{enumerate}

\end{definition}

\begin{remark}
Note that, if $A = \{1,\ldots, n\}$ and $da$ is the counting measure on $A$, we get the definition of the multiphase groupoid with boundary $\mdiff(M,\partial M)\tto \mdens(M)$ as given in Section \ref{sec:kinematics_fluids}.
\end{remark}

\begin{remark}
The evaluation at $a\in A$ of a generalized density $\bmu\in \gdens(M)$ represents the density $\mu_a$ of the $a$-th phase of a generalized flow filling $M$ under the assumption that the boundary is impermeable to each phase as in Section \ref{sec:kinematics_fluids}. Moreover, each source-fiber can be viewed as the configuration space of such generalized flows.
\end{remark}

\begin{remark}\label{rmk:gen_coherent}
The groupoid $\gdiff(M,\partial M)\tto \gdens(M)$ comes with a subgroupoid $\gdiff_\Delta(M,\partial M)\tto \gdens(M)$. The arrow space is made of the generalized diffeomorphisms $\bphi\in \gdiff(M,\partial M)$ such that $\phi_a = \phi_{a'}$ on $\partial M$ for each $a,a'\in A$. Source-fibers of this subgroupoid can be viewed as the configuration space of a generalized flow filling $M$ satisfying the coherent impermeability condition (cf. Section \ref{sec:coherent_impermeability}).
\end{remark}

The space of generalized velocity fields of a generalized flow confined by a boundary that is impermeable to each phase corresponds to the Lie algebroid $\gvect(M,\partial M)\to \gdens(M)$.

\begin{proposition}

The Lie algebroid $\gvect(M,\partial M) \to \gdens(M)$ corresponding to the Lie groupoid $\gdiff(M,\partial M)\tto\gdens(M)$ is as follows.
\begin{enumerate}
  \item The fiber over a generalized density $\bmu$ is the space $\gvect(M,\partial M, \bmu)$ of generalized velocity fields, i.e. maps $\bu: A\to \vect(M)$ such that $\int_A\L_{u_a}\mu_a \, da = 0$ and $u_a|_{\partial M}\in T\partial M$.
  \item The anchor map $\#:\gvect(M,\partial M)\to T\gdens(M)$ is given by the negative Lie derivative 
      $$\#_\bmu \bu : a \mapsto -\L_{u_a}\mu_a$$ 
      and the Lie bracket $\lbr\cdot,\cdot\rbr$ on smooth sections of $\gvect(M,\partial M)$ is defined as in \eqref{sectionsBracket}.
\end{enumerate}

\end{proposition}

\begin{remark}

The Lie algebroid $\gvect(M,\partial M)$ comes with the Lie subalgebroid $\gvect_\Delta(M,\partial M)\to \gdens(M)$ corresponding to the subgroupoid $\gdiff_\Delta(M,\partial M)\to \gdens(M)$. It can be viewed as the space of generalized velocity fields under coherent impermeability at the boundary.

\end{remark}

To describe the dynamics of generalized flows, we equip the manifold $M$ with a Riemannian metric $g$ that is compatible with the volume form $\vol$. The metric $g$ induces an $L^2$-type vector bundle metric on the Lie algebroid $\gvect(M,\partial M)$ as follows: for $\bu,\bv\in \gvect(M,\partial M,\bmu)$, we have
$$\langle \bu,\bv\rangle_{L^2}:= \int_A\int_M g(u_a,v_a)\, \mu_a\, da.$$
Then the following result extends Theorem \ref{thm:Main2} to the setting of generalized flows.

\begin{theorem}
Assume that $\partial M$ is a totally geodesic hypersurface of $M$. Then the generalized flow equations with phasewise impermeability
\begin{equation}\label{Brenier}
\begin{cases}
\partial_t(\rho_a u_a) + \div(\rho_a u_a\otimes u_a) + \rho_a \nabla p =0, \\
\partial_t\rho_a + \div(\rho_a u_a) = 0,\\
\int_A \div(\rho_a u_a) \, da= 0,\\
u_a|_{\partial M} \in T\partial M,
\end{cases} 
\end{equation}
describe the velocity along a geodesic for the $L^2$-metric on a source fiber of the groupoid $\gdiff(M,\partial M)$. Equivalently, they are Euler-Arnold equations corresponding to the $L^2$-metric on $\gvect(M,\partial M)$.
\end{theorem}

\begin{remark}
The pressure field $\nabla p$ is common for all phases. It is completely determined by the phase velocities $u_a$ and densities $\rho_a$ only. It is the solution to the homogeneous Neumann boundary value problem:
\begin{equation*}
  \begin{cases}
    -\Delta p = \div\left(\int_A \div(\rho_au_a\otimes u_a)\, da\right) & \mbox{in } M \\
    g(\nabla p, N) = 0 & \mbox{on } \partial M.
  \end{cases}
\end{equation*}

\end{remark}

\begin{remark}
As in the case of multiphase flows, if $\partial M$ is not totally geodesic in $M$, the same result applies on the smaller algebroid $\gvect_\Delta(M,\partial M)$. In that case, the generalized flow equations with the coherent impermeability condition
\begin{equation}
\begin{cases}
\partial_t(\rho_a u_a) + \div(\rho_a u_a\otimes u_a) + \rho_a \nabla p =0, \\
\partial_t\rho_a + \div(\rho_a u_a) = 0,\\
\int_A \div(\rho_a u_a) \, da= 0,\\
u_a|_{\partial M} = u_{a'}|_{\partial M} \in T\partial M,
\end{cases} 
\end{equation}
describe the velocity along a geodesic for the induced $L^2$-metric on a source fiber of $\gdiff_\Delta(M,\partial M)$. Equivalently, they are Euler--Arnold equations for the induced $L^2$-metric on $\gvect_\Delta(M,\partial M)$.
\end{remark}

\newpage

\begin{appendices}

\addtocontents{toc}{\protect\setcounter{tocdepth}{1}}

\section{Multiphase Hodge decompositions for smooth Riemannian manifolds with and without boundary}\label{app:hodge}

This appendix contains an overview of the theory of Hodge decompositions on vector fields and differential $1$-forms for Riemannian manifolds with or without boundary. It also presents their natural extensions to the multiphase setting, which prove Lemma \ref{lem:cc_repr}, Remark \ref{rmk:cc_repr_restricted} and Remark \ref{rmk:helm_hodge}.

\subsection{Notations and conventions}

Let $(M,g)$ be an orientable $m$-dimensional smooth Riemannian manifold with or without boundary, oriented with the Riemannian volume form $\vol$. Let $\flat: \vect(M)\to \Omega^1(M)$ be the \say{musical flat} operator associated to the metric $g$ and $\sharp = \flat^{-1}$ its inverse. If $\partial M\neq \varnothing$, let $N$ be the outward-pointing unit normal field defined on $\partial M$.

Fix $n\ge 1$ and $c_j>0$ such that $\sum_{j=1}^nc_j = \int_M\vol$. From Section \ref{sec:kinematics_fluids}, we recall the definition of the space of multiphase densities:
$$\mdens(M) = \left\{\bmu =(\mu_1,\dots, \mu_n)\in \Omega^m(M)^n:\ \mu_j>0, \, \sum\nolimits_j \mu_j = \vol,\, \int_M \mu_j = c_j \ \mbox{for all } j\right\}.$$
For any fixed $\bmu\in \mdens(M)$, we define the \emph{$\bmu$-weighted $L^2$ inner product} on $\vect(M)^n$: 
\begin{equation}\label{weighted_L2_fields}
\langle \bu, \bv\rangle_{L^2} := \sum\nolimits_j \int_M g(u_j,v_j)\, \mu_j.
\end{equation}
Here and below we denote by $\bu = (u_1,\ldots, u_n)$ a general element of $\vect(M)^n$ and by $\bar u_{\bmu}\in \vect(M)$ the weighted vector field $\sum\nolimits_{j=1}^n \rho_ju_j$, where $\rho_j = \mu_j/\vol$. 

\begin{definition}
We define the following vector subspaces of $\vect(M)^n$.
\begin{itemize}[leftmargin=*]
  \item The space of multi-fields with the same normal component on the boundary $\mv(M,\partial M):= \{\bu\in \vect(M)^n:\; g(u_j,N)|_{\partial M} = g(u_i,N)|_{\partial M}\ \forall i,j=1,\ldots, n\}$.
  \item The space of multi-fields coinciding on the boundary $\mv_\Delta(M,\partial M):= \{\bu\in \vect(M)^n:\, u_j|_{\partial M} = u_i|_{\partial M} \ \forall i,j=1,\ldots, n\}$.
  \item The space of weighted divergence-free multi-fields $\mvect(M,\bmu) := \left\{\bu\in \vect(M)^n:\, \div(\um) = 0 \right\}$.
  \item The space of weighted divergence-free and tangent-to-the-boundary multi-fields $\mvect_\Sigma(M,\partial M, \bmu) := \left\{\bu\in \vect(M)^n:\, \div(\um) = 0, \, \um|_{\partial M}\in T\partial M\right\}$.
  \item The space of weighted divergence-free multi-fields whose components are all tangent to the boundary $\mvect(M,\partial M, \bmu) := \left\{\bu\in \vect(M)^n:\, \div(\um) = 0,\, u_j|_{\partial M}\in T\partial M\ \mbox{for all } j\right\}$.
  \item The space of weighted divergence-free multi-fields coinciding on the boundary $\mvect_\Delta(M,\partial M, \bmu):= \left\{\bu\in \vect(M)^n:\, \div(\um) = 0,\, u_j|_{\partial M} = u_i|_{\partial M}\in T\partial M\  \mbox{for all } i,j \right\}$.
\end{itemize}
\end{definition}

Next, for any $\bmu\in \mdens(M)$, we define the \emph{$\bmu$-weighted $L^2$ inner product} on $\Omega^1(M)^n$:
\begin{equation}\label{weighted_L2_forms}
\langle \balpha, \bbeta\rangle_{L^2} := \sum\nolimits_j \int_M \alpha_j(\beta_j^\sharp)\, \mu_j.
\end{equation}
Here and below we denote by $\balpha = (\alpha_1,\ldots, \alpha_n)$ a general element of $\Omega^1(M)^n$ and by $\am\in \Omega^1(M)$ the weighted $1$-form  $\sum\nolimits_{j=1}^n \rho_j\alpha_j$, where $\rho_j = \mu_j/\vol$. 

\begin{definition}
We define the following vector subspaces of $\Omega^1(M)^n$:
\begin{align*}
& \mo(M,\partial M) := \{\balpha\in \Omega^1(M)^n:\, \alpha_j(N)|_{\partial M} = \alpha_i(N)|_{\partial M}\ \mbox{for all } i,j\};\\
& \mo_\Delta(M,\partial M) := \{\balpha\in \Omega^1(M)^n:\, \alpha_j|_{\partial M} = \alpha_i|_{\partial M} \ \mbox{for all } i,j\};\\
& \mo_{cc}(M,\bmu) := \left\{\balpha\in \Omega^1(M)^n:\, d^*\am = 0\right\};\\
& \mo_{\Sigma, cc}(M,\partial M, \bmu) := \left\{\balpha\in \Omega^1(M)^n:\, d^*\am = 0, \, \am(N)|_{\partial M} = 0\right\};\\
& \mo_{cc}(M,\partial M, \bmu):= \left\{\balpha\in \Omega^1(M)^n:\, d^*\am = 0, \, \alpha_j(N)|_{\partial M} = 0 \ \mbox{for all } j\right\};\\
& \mo_{\Delta, cc}(M,\partial M, \bmu):= \left\{\balpha\in \Omega^1(M)^n:\, d^*\am = 0,\, \alpha_j|_{\partial M} = \alpha_i|_{\partial M},\ \alpha_j(N)|_{\partial M} = 0\  \mbox{for all } i,j \right\}.
\end{align*}
\end{definition}

\begin{remark}
In the above definition, $d^*:\Omega^1(M)\to C^\infty(M)$ denotes the formal adjoint of the de Rham differential, corresponding to the metric $g$ on $M$. More precisely, it is the unique linear operator that satisfies
$$\int_M (d^*\alpha)\, f \,\vol = \int_M \alpha(\nabla f)\, \vol$$
for each $\alpha\in \Omega^1(M)$ and $f\in C^\infty(M)$.
\end{remark}

\begin{remark}
Notice that the metric flat map $\flat:\vect(M)^n\to \Omega^1(M)^n$ and its inverse $\sharp$ are isometries for every $\bmu$-weighted $L^2$ product by definition.
\end{remark}

\subsection{Classical and Multiphase Hodge decompositions for smooth Riemannian manifolds}

We first assume $\partial M = \varnothing$. Then we have the following.

\begin{proposition}[Helmholtz--Hodge decomposition for manifolds without boundary]\label{prop:hh_nb}

The space of smooth vector fields on $M$ is isomorphic to the following orthogonal direct sum:
$$\vect(M) = \svect(M)\oplus_{L^2}\grad(M),$$
where orthogonality is understood in the sense of the $L^2$-product of vector fields. Here $\svect(M)$ denotes the space of divergence-free vector fields and $\grad(M)$ denotes the space of gradient fields.

\end{proposition}

\begin{proof}
We first show that $\svect(M) \bot_{L^2} \grad(M)$. Let $u\in \vect(M)$ with $\div(u) = 0$ and $f\in C^\infty(M)$. We compute
$$\langle u, \nabla f\rangle_{L^2} = \int_M g(u, \nabla f)\, \vol = - \int_M f\, \div(u)\, \vol = 0,$$
thanks to Green's formula for Riemannian manifolds without boundary. Then, we fix an arbitrary vector field $v\in \vect(M)$. Let $f\in C^\infty(M)$ be the unique solution, up to an additive constant, of the Poisson equation
$$\Delta f = \div(v)\quad \mbox{in } M.$$
To conclude, we claim that $u:= v-\nabla f$ is an element of $\svect(M)$. We compute
$$\div(u) = \div(v-\nabla f) = \div(v) - \Delta f = 0.$$
\end{proof}

\begin{corollary}[Hodge decomposition for manifolds without boundary]

The space of smooth $1$-forms on $M$ is isomorphic to the following orthogonal direct sum:
$$\Omega^1(M) = \Ker(d^*)\oplus_{L^2} dC^\infty(M),$$
where orthogonality is understood in the sense of the $L^2$-product of differential $1$-forms.

\end{corollary}

\begin{proof}
It suffices to observe that $\flat(\svect(M)) = \ker(d^*)$ and $\flat(\grad(M)) = dC^\infty(M)$. The conclusion follows from the fact that $\flat:\vect(M)\to \Omega^1(M)$ is an isometry.
\end{proof}

\begin{proposition}[Multiphase Helmholtz--Hodge decomposition for manifolds without boundary]\label{prop:mult_hh_nb}
  
For each fixed $\bmu\in \mdens(M)$, we have:
$$\vect(M)^n = \mvect(M,\bmu) \oplus_{L^2} \delta(\grad(M))$$
where $\delta: \vect(M)\to \vect(M)^n$ is the diagonal embedding. Here orthogonality is understood in the sense of the $\bmu$-weighted $L^2$-product \eqref{weighted_L2_fields}.
  
\end{proposition}

\begin{proof}
  
We first prove that $\delta(\grad(M)) \perp_{L^2} \mvect(M,\bmu)$. Let $f\in C^{\infty}(M)$, $(u_1,\dots,u_n)\in \mvect(M,\boldsymbol\mu)$ and compute 
$$\langle \bu, \delta(\nabla f)\rangle_{L^2} =  \sum\nolimits_j \int_M g(u_j, \nabla f) \mu_j = -\int_M f\, \div(\um)\, \vol = 0$$
thanks to Green's formula for Riemannian manifolds without boundary.
Next, for any given $\bv\in \vect(M)^n$, let $f\in C^\infty(M)$ be the unique solution, up to additive constants, of the Poisson equation
$$\Delta f = \div\left(\sum\nolimits_{j=1}^n\rho_jv_j\right).$$
To conclude the proof, we claim that $\bu:= \bv - \delta(\nabla f)$ is an element of $\mvect(M,\bmu)$. Indeed, notice that
\begin{align*}
  \sum\nolimits_j \L_{u_j}\mu_j &= \sum\nolimits_j\div (\rho_j(v_j - \nabla f)) \vol \\
  & = \div \left(\sum\nolimits_j\rho_jv_j - \left(\sum\nolimits_j\rho_j\right)\nabla f\right) \vol\\
  & = \div \left(\sum\nolimits_j\rho_jv_j\right)\, \vol - \Delta f\, \vol = 0.
\end{align*}
  
\end{proof}

\begin{corollary}[Multiphase Hodge decomposition for manifolds without boundary]\label{cor:mult_h_nb}

For each fixed $\bmu\in \mdens(M)$, we have:
$$\Omega^1(M)^n = \mo_{cc}(M,\bmu) \oplus_{L^2} \delta(dC^\infty(M))$$
where $\delta: \Omega^1(M)\to \Omega^1(M)^n$ is the diagonal embedding.
Here orthogonality is understood in the sense of the $\bmu$-weighted $L^2$-product \eqref{weighted_L2_forms}.

\end{corollary}

\begin{remark}
This Corollary is equivalent to Proposition 3.11 in \cite{IzKh2023}.
\end{remark}

\begin{proof}[Proof of Corollary \ref{cor:mult_h_nb}]
It suffices to observe that $\flat(\mvect(M,\bmu)) = \mo_{cc}(M,\bmu)$ and $\flat(\delta(\grad(M))) = \delta(dC^\infty(M))$. The conclusion follows from the fact that $\flat:\vect(M)^n\to \Omega^1(M)^n$ is an isometry.
\end{proof}

From now on, we assume $\partial M\neq \varnothing$. Then we have the following.

\begin{proposition}[Helmholtz--Hodge decomposition for manifolds with boundary]\label{prop:hh_b}

The space of smooth vector fields on $M$ is isomorphic to the following orthogonal direct sum:
$$\vect(M) = \svect(M,\partial M)\oplus_{L^2}\grad(M),$$
where orthogonality is understood in the sense of the $L^2$-product of vector fields. Here $\svect(M,\partial M)$ denotes the space of divergence-free vector fields on $M$ that are tangent to $\partial M$.
\end{proposition}

\begin{proof}
We first show that $\svect(M,\partial M) \bot_{L^2} \grad(M)$. Let $u\in \svect(M, \partial M)$ and $f\in C^\infty(M)$. We compute
$$\langle u, \nabla f\rangle_{L^2} = \int_M g(u, \nabla f)\, \vol = \int_{\partial M} f\, g(u,N)\, dS - \int_M f\, \div(u)\, \vol = 0,$$
thanks to Green's formula for Riemannian manifolds with boundary. Then, consider an arbitrary vector field $v\in \vect(M)$. Let $f\in C^\infty(M)$ be the unique solution, up to an additive constant, of the Neumann boundary value problem
\begin{equation*}
  \begin{cases}
    \Delta f = \div(v) & \mbox{in } M \\
    g(\nabla f, N) = g(v,N) & \mbox{on } \partial M.
  \end{cases}
\end{equation*}
A solution to the above problem does exist since the compatibility condition for the Neumann problem is satisfied by the divergence theorem. To conclude, we claim that $u:= v-\nabla f$ is an element of $\svect(M,\partial M)$. We compute $\div(u) = \div(v-\nabla f) = \div(v) - \Delta f = 0$, and
$$g(u, N) = g(v-\nabla f, N) = g(v,N) - g(\nabla f,N) = 0.$$
\end{proof}

\begin{corollary}[Hodge decomposition for manifolds with boundary]

The space of smooth $1$-forms on $M$ is isomorphic to the following orthogonal direct sum:
$$\Omega^1(M) = \Omega^1_{cc}(M,\partial M)\oplus_{L^2} dC^\infty(M),$$
where orthogonality is understood in the sense of the $L^2$-product of differential $1$-forms. Here $\Omega^1_{cc}(M,\partial M)$ is the space of $1$-forms $\alpha$ such that $d^*\alpha = 0$ and $\alpha(N)|_{\partial M} = 0$.

\end{corollary}

\begin{proof}
It suffices to observe that $\flat(\svect(M,\partial M)) = \Omega^1_{cc}(M,\partial M)$ and $\flat(\grad(M)) = dC^\infty(M)$. The conclusion follows from the fact that $\flat:\vect(M)\to \Omega^1(M)$ is an isometry.
\end{proof}

\begin{theorem}[Multiphase Helmholtz--Hodge decomposition for manifolds with boundary]\label{thm:mult_hh_b}
  
For each fixed $\bmu\in \mdens(M)$, we have:
$$\vect(M)^n = \mvect_\Sigma(M,\partial M, \bmu) \oplus_{L^2} \delta(\grad(M))$$
where $\delta: \vect(M)\to \vect(M)^n$ is the diagonal embedding. Here orthogonality is understood in the sense of the $\bmu$-weighted $L^2$-product \eqref{weighted_L2_fields}.

\end{theorem}

\begin{proof}
We first prove that $\delta(\grad(M)) \perp_{L^2} \mvect_\Sigma(M,\partial M, \bmu)$. Let $f\in C^{\infty}(M)$, $\bu = (u_1,\dots,u_n)\in \mvect_\Sigma(M,\partial M, \bmu)$ and $\rho_j:= \mu_j/\vol$. We compute 
\begin{align*}
\langle \bu, \delta(\nabla f)\rangle_{L^2} &= \sum\nolimits_j \int_M g(u_j, \nabla f) \mu_j \\
& = \sum\nolimits_j\left(\int_{\partial M} f\, g(\rho_ju_j, N)\, dS -\int_M f \, \div(\rho_ju_j)\, \vol \right) = \\
& = \int_{\partial M} f\, g(\um, N)\, dS -\int_M f \,\div(\um)\, \vol = 0
\end{align*}
thanks to Green's formula for Riemannian manifolds with boundary.
Next, consider any $\bv\in \vect(M)^n$. Let $f\in C^\infty(M)$ be the unique solution, up to additive constants, of the Neumann boundary value problem
\begin{equation}\label{neum_prob1}
\begin{cases}
\Delta f = \div\left(\sum\nolimits_j\rho_jv_j\right) & \mbox{in } M,\\
g(\nabla f, N) = g \left(\sum\nolimits_j\rho_jv_j, N\right) & \mbox{on } \partial M.
\end{cases}
\end{equation}
A solution to problem \eqref{neum_prob1} does exist, as the compatibility condition for the Neumann problem follows from the divergence theorem. To conclude, we claim that $\bu:= \bv - \delta(\nabla f)$ is an element of $\mvect_\Sigma(M,\partial M, \bmu)$. Indeed, we compute
\begin{align*}
\div\left(\sum\nolimits_j\rho_j u_j\right) & = \div \left(\sum\nolimits_j\rho_jv_j\right) - \div\left(\sum\nolimits_j\rho_j\nabla f\right) = \div \left(\sum\nolimits_j\rho_jv_j\right) - \Delta f = 0.
\end{align*}
Moreover, on $\partial M$, we have
$$g\left(\sum\nolimits_j \rho_j u_j, N\right) = g\left(\sum\nolimits_j(\rho_j(v_j - \nabla f)), N\right) = g\left(\sum\nolimits_j\rho_jv_j, N\right) - g(\nabla f, N) = 0.$$
\end{proof}

\begin{corollary}[Multiphase Hodge decomposition for manifolds with boundary]\label{cor:mult_h_b}

For each fixed $\bmu\in \mdens(M)$, we have:
$$\Omega^1(M)^n = \mo_{\Sigma, cc}(M,\partial M, \bmu) \oplus_{L^2} \delta(dC^\infty(M)),$$
where $\delta: \Omega^1(M)\to \Omega^1(M)^n$ is the diagonal embedding. Here orthogonality is understood in the sense of the $\bmu$-weighted $L^2$-product \eqref{weighted_L2_forms}.

\end{corollary}

\begin{proof}
It suffices to observe that $\flat(\mvect_\Sigma(M,\partial M, \bmu)) = \mo_{\Sigma, cc}(M,\partial M, \bmu)$ and $\flat(\delta(\grad(M))) = \delta(dC^\infty(M))$. The conclusion follows from the fact that $\flat:\vect(M)^n\to \Omega^1(M)^n$ is an isometry.
\end{proof}

We conclude the appendix by presenting the Hodge-type decompositions corresponding to the phasewise and coherent impermeability conditions for multiphase fluids in $M$. They are defined only on proper subspaces of $\vect(M)^n$ and $\Omega^1(M)^n$.

\begin{theorem}\label{thm:hh_dec_restricted}
For each fixed $\bmu\in \mdens(M)$, the following orthogonal decompositions hold:
\begin{align}
\mv(M,\partial M) &= \mvect(M,\partial M, \bmu) \oplus_{L^2} \delta(\grad(M)), {\label{phasewise_dec}}\\
\mv_\Delta(M,\partial M) &= \mvect_\Delta(M,\partial M, \bmu) \oplus_{L^2} \delta(\grad(M)) {\label{coherent_dec}}.
\end{align}
Here orthogonality is understood in the sense of the $\bmu$-weighted $L^2$-product \eqref{weighted_L2_fields}.
\end{theorem}

\begin{proof}

We notice that \eqref{coherent_dec} follows from \eqref{phasewise_dec}. Indeed, we observe $\delta(\grad(M))\subset \mv_\Delta(M,\partial M)\subset \mv(M,\partial M)$ and $\mvect_\Delta(M,\partial M, \bmu) = \mvect(M,\partial M, \bmu) \cap \mv_\Delta(M,\partial M)$. So it suffices to prove \eqref{phasewise_dec}.

Observe that the orthogonality of the factors $\delta(\grad(M)) \perp_{L^2} \mvect(M,\partial M, \bmu)$ follows from Theorem \ref{thm:mult_hh_b} and the fact that $\mvect(M,\partial M, \bmu)\subset \mvect_\Sigma(M,\partial M, \bmu)$.
Next, we fix any $\bv\in \mv(M,\partial M)$. Let $f_k\in C^\infty(M)$ be the unique solution, up to an additive constant, of the Neumann boundary value problem
\begin{equation}\label{neum_prob2}
\begin{cases}
\Delta f_k = \div\left(\sum\nolimits_j\rho_jv_j\right) & \mbox{in } M\\
g(\nabla f_k, N) = g(v_k, N) & \mbox{on } \partial M,
\end{cases}
\end{equation}
where $\rho_k = \mu_k/ \vol$ for all $k = 1,\ldots, n$. A solution to problem \eqref{neum_prob2} does exist because of its ellipticity and since the compatibility condition for the Neumann problem follows from the condition $\bv\in \mv(M,\partial M)$. Indeed, we compute
$$\int_M\div\left(\sum\nolimits_j\rho_jv_j\right) \, \vol = \int_{\partial M} \sum\nolimits_j \rho_j\, g(v_j, N) \, dS = \int_{\partial M} \left(\sum\nolimits_j \rho_j\right) g(v_k, N) \, dS = \int_{\partial M} g(v_k, N)\, dS,$$
where the first equality follows from the divergence theorem. Furthermore, since $g(v_1,N) = g(v_k,N)$ on $\partial M$, we get $f := f_1 = f_k$ up to an additive constant for all $k =1,\ldots, n$. To conclude, we claim that $\bu:= \bv - \delta(\nabla f)$ is an element of $\mvect(M,\partial M, \bmu)$. Indeed, we compute
\begin{align*}
\div\left(\sum\nolimits_j\rho_j u_j\right) & = \div \left(\sum\nolimits_j\rho_jv_j\right) - \div\left(\sum\nolimits_j\rho_j\nabla f\right) = \div \left(\sum\nolimits_j\rho_jv_j\right) - \Delta f = 0.
\end{align*}
Moreover, on $\partial M$, we have
$$g(u_k, N) = g(v_k, N) - g(\nabla f, N) = g(v_k, N) - g(\nabla f_k, N) = 0$$
for all $k$.

\end{proof}

\begin{corollary}\label{cor:h_dec_restricted}

For each fixed $\bmu\in \mdens(M)$, the following orthogonal decompositions hold:
\begin{align*}
\mo(M,\partial M) &= \mo_{cc}(M,\partial M, \bmu) \oplus_{L^2} \delta(dC^\infty(M)),\\
\mo_\Delta(M,\partial M) &= \mo_{\Delta, cc}(M,\partial M, \bmu) \oplus_{L^2} \delta(dC^\infty(M)).
\end{align*}
Here orthogonality is understood in the sense of the $\bmu$-weighted $L^2$-product \eqref{weighted_L2_forms}.

\end{corollary}

\begin{proof}
  
It suffices to observe that $\flat(\delta(\grad(M))) = \delta(dC^\infty(M))$, $\flat(\mvect(M,\partial M, \bmu)) = \mo_{cc}(M,\partial M, \bmu)$, \\ $\flat(\mvect_\Delta(M,\partial M, \bmu)) = \mo_{\Delta, cc}(M,\partial M, \bmu)$. The conclusion follows from the fact that $\flat:\vect(M)^n\to \Omega^1(M)^n$ is an isometry.

\end{proof}

\section{Mechanics on Lie groupoids and algebroids}\label{app:groupoids}

This appendix contains the most relevant facts about Lie groupoids and Lie algebroids (see \cite{Mk2005} for details) and about groupoid Euler-Arnold equations (see \cite{IzKh2023} and \cite{IzKh2018}). It also contains the proof of Proposition \ref{prop:poisson_bracket_fluids}.

\subsection{Lie groupoids}

Let $\B$ be a collection of elements. Then a groupoid is a collection of maps between elements in $\B$ which is closed under composition and inversion. A more formal definition is as follows.

\begin{definition}
A \textit{groupoid} $\G \rightrightarrows \B$ is a pair of sets, $\B$ (the set of \textit{objects}) and $\G$ (the set of \textit{arrows}), endowed with the following structures:
\begin{enumerate} \item There are two maps $\src,\trg \colon \G \to \B$, called the \textit{source} map and the \textit{target} map.
\item There is a partial binary operation $(g, h) \mapsto gh$ on $\G$, which is defined for all pairs $g,h \in \G$ such that $\src(g) = \trg(h)$, and has the following properties.

\begin{enumerate}
\item  The source of the product is the source of the arrow applied first: $
\src(gh) = \src(h)$, while the target of the product is the target of the arrow applied second: $\trg(gh) = \trg(g).$
\item Associativity: $g(hk) = (gh)k$ whenever any of these expressions is well-defined.
\item Identity: for each $x \in \B$, there is an element $\id_x \in \G$ such that $\src(\id_x) = \trg(\id_x) = x$ and for every $g \in \G$ one has $\id_{\trg(g)} \cdot  g =  g\cdot \id_{\src(g)} = g$.
\item Inverse: for each $g \in \G$, there is an element $g^{-1} \in \G$ such that $\src(g^{-1}) = \trg(g)$, $\trg(g^{-1}) = \src(g)$, 
$g^{-1}g = \id_{\src(g)}$, and $gg^{-1} = \id_{\trg(g)}.$
\end{enumerate}
\end{enumerate}
\end{definition}

We often use the term \textit{groupoid} referring to the set of arrows $\G$. If $\G \rightrightarrows \B $ is a groupoid, we say that $\G$ is a groupoid over $\B$.

A groupoid $\G \rightrightarrows \B$ is called a \textit{Lie groupoid} if $\G, \B$ are manifolds, the source and target maps are submersions, and the maps $(g, h) \mapsto gh$, $x \mapsto \id_x$, and $g \mapsto g^{-1}$ are 
smooth. 

\begin{remark}
The domain of the multiplication map is $\{(x,y) \in \G \times \G \mid \src(x) = \trg(y)\}$. The requirement that $\src$ and $\trg$ are submersions guarantees that this set is a submanifold of  $\G \times \G$, so smoothness of multiplication is well-defined.
\end{remark}

\begin{example}\label{ex:groupoids} 
\begin{enumerate}[label=(\alph*)] 

\item Any Lie group $G$ is a Lie groupoid over a point.

\item Let $\B$ be a smooth manifold, and let $G$ be a Lie group acting on $\B$. Then one can define the so-called \textit{action} (or \textit{transformation}) Lie groupoid $G \ltimes \B  \rightrightarrows \B$. The points of $G \ltimes \B$ are triples $(x,y,g)$, where $x,y \in \B$, $g \in G$, and $gx= y$. The source map is given by $\src(x,y,g) := x$, the target map is $\trg(x,y,g) := y$, and the multiplication is defined by $(y,z,h)(x,y,g) := (x,z,hg)\,.$ 
\end{enumerate}
\end{example}

Recall several standard notions related to groupoids.
\begin{definition}
A groupoid $\G \rightrightarrows \B$ is called \textit{transitive} if for any $x, y\in \B$ there exists $g \in \G$ such that $\src(g) = x$ and $\trg(g) = y$.  For applications in this paper we will consider only transitive groupoids.

\end{definition}

For instance, an action groupoid  $G \ltimes \B$ is transitive if and only if the $G$-action on $\B$ is transitive.

\begin{definition}
Let $\G \rightrightarrows \B$ be a groupoid.  Then the \textit{source fiber} $\G_x$ of $\G$ corresponding to $x \in \B$ is the set  $\G_x := \{ g \in \G \mid \src(g) = x\}$.
\end{definition}

\begin{definition}
Let $\G\tto \B$ be a Lie groupoid and let $\H\subseteq \G$. We say that $\H$ is a \emph{Lie subgroupoid of $\G\tto \B$} if $\H$ is an immersed submanifold of $\G$ and is closed under inversion and multiplication of composable arrows, i.e.
$$g^{-1}\in \H,\quad gh\in \H,\quad \mbox{for all composable }\; g,h\in \H.$$
In this case $\H\tto \B$ is a Lie groupoid. Source, target and partial multiplication of $\H$ are inherited from $\G$.
\end{definition}

\subsection{Lie algebroids and Poisson vector bundles}
The infinitesimal object associated with a Lie groupoid is a Lie algebroid.

\begin{definition}
A \textit{Lie algebroid} $\A$ over a manifold $\B$ is a vector bundle $\A \to \B$ endowed with a Lie bracket $\lbr\cdot ,\cdot\rbr$ on smooth sections and a vector bundle morphism $\# \colon \A \to T \B$, called the \textit{anchor map}, such that for any two smooth sections $\zeta, \eta$ of $\A$ and any smooth function $f \in C^\infty(\B)$, one has the following version of the Leibniz rule:
\begin{equation}
\lbr\zeta,f\eta\rbr = f\lbr\zeta,\eta\rbr + (\L_{\#\zeta}  f) \eta\,.
\end{equation}
\end{definition}

\begin{remark}
Here and in what follows $ \L_{\#\zeta} f = df(\#\zeta)$ stands for the derivative of the function $f$ along the vector field $\#\zeta\in \X(\B)$.
\end{remark}

\begin{definition}

Let $\A\to \B$ be a Lie algebroid. We say that a Lie algebroid $\A'\to \B$ is a \emph{Lie subalgebroid of $\A\to \B$} if it is a vector subbundle of $\A\to \B$ and its space of smooth sections is closed under $\lbr\cdot,\cdot\rbr_\A$, i.e.
$$\lbr \Gamma(\A'),\Gamma(\A')\rbr_\A \subseteq \Gamma(\A').$$
In this case we have $\#_{\A'} = (\#_\A)|_{\A'}$ and $\lbr S,T\rbr_{\A'} = \lbr S,T\rbr_\A$ for all $S,T\in \Gamma(\A')$.

\end{definition}

Every Lie groupoid $\G\rightrightarrows \B$ is associated with a Lie algebroid $\A(\G)\to\B$. It is constructed in the following natural way.

\begin{enumerate}
  \item The fiber of $\A(\G)$ over $x\in \B$ is the tangent space to the source fiber $\G_x$ at $\id_x$.
  \item The anchor map $\#_x:\A(\G)_x\to T_x\B$ on the fiber of $\A(\G)$ over $x\in \B$ is defined as the differential of the target map $\trg : \G_x\to \B$ restricted to the source fiber $\G_x$.
  \item If $U,V$ are smooth sections of $\A(\G)\to \B$, then
        $$\lbr U,V\rbr (x) := [\tilde U,\tilde V](\id_x)$$
        where $[\cdot,\cdot]$ denotes the Lie bracket of vector fields over $\G$ and $\tilde U$ (respectively $\tilde V$) is the unique right-invariant vector field over $\G$ which extends the section $U$ (respectively $V$) and is tangent to source fibers.
\end{enumerate}

\begin{remark}
If $\H\tto \B$ is a Lie subgroupoid of a Lie groupoid $\G\tto \B$, then the Lie algebroid $\A(\H)\to \B$ is a Lie subalgebroid of $\A(\G)\to \B$. 
\end{remark}

Here are Lie algebroids associated to examples \ref{ex:groupoids}.

\begin{example}\label{ex:algebroids}

\begin{enumerate}[label=(\alph*)] 

\item Let $G$ be a Lie group. Its associated Lie algebra $\g$ (considered as a vector bundle over a point $\{*\}$) is the Lie algebroid corresponding to the Lie groupoid $G\rightrightarrows \{*\}$.

\item Let $G$ be a Lie group acting on a manifold $\B$ and let $G\ltimes \B\rightrightarrows \B$ be the associated action Lie groupoid. Its associated Lie algebroid is called the \textit{action Lie algebroid} and it is denoted $\g \ltimes \B\to \B$, where $\g$ is the Lie algebra of the group $G$. As a vector bundle, $\g \ltimes \B$ is a trivial bundle over $\B$ with fiber $\g$. The anchor map $\g \ltimes \B \to T \B$ is defined for an element $(u,x) \in \g \ltimes \B$ (where $u \in \g$ and $x \in \B$) by $\#(u, x) = \rho_u({x}) $, with $\rho_u$ being the infinitesimal generator of the $G$-action corresponding to $u \in \g$. The bracket of sections is given by 
    \begin{equation}\label{actionBracket}
    \lbr U,V\rbr (x) := [U(x), V(x)]_{\g} + \L_{\#U} V(x)- \L_{\#V}  U(x)\,,
    \end{equation}
    where the derivatives $\L_{\#U}V$, $\L_{\#V}U$ are defined by identifying sections of $\g \ltimes \B$ with $\g$-valued functions on $\B$. 
\end{enumerate}
\end{example}

Recall that the dual space $\g^*$ of any Lie algebra $\g$ carries a natural linear Poisson structure.
This result extends to the algebroid setting and the corresponding dual object to a Lie algebroid is a Poisson vector bundle.

\begin{definition}
A \emph{Poisson vector bundle} $E \to B$ is a vector bundle whose total space $E$ is endowed with a fiberwise linear Poisson structure, that is a Poisson structure such that the bracket of any two fiberwise linear functions is again a fiberwise linear function.
\end{definition}

A basic example of a Poisson vector bundle is a vector space endowed with a linear Poisson structure (which is a Poisson vector bundle over a point). It is the dual to the Lie algebroid from Example \ref{ex:algebroids}(a). For general Lie algebroids, one has the following result.

\begin{proposition} 
The dual bundle $\A^* \to \B$ of any Lie algebroid $\A \to \B$ has a natural structure of a Poisson vector bundle\footnote{Note that, if the fibers of $\A$ are infinite-dimensional, then the fibers of $\A^*$ consist of sufficiently regular functionals on fibers of $\A$ and the Poisson structure may be only partially defined (see \cite{convenientPoisson}).}. The Poisson structure on $\A^*$ is uniquely determined by requiring that for arbitrary fiberwise linear functions $\zeta ,\eta$ and an arbitrary fiberwise constant function~$f$, one has
$\{ \zeta,\eta\} := \lbr\zeta,\eta\rbr$ and $\{\zeta, f\} :=\L_{\#\zeta} f\,.$ Here we identify fiberwise linear functions on $\A^*$ with sections of $\A$, and fiberwise constant functions on $\A^*$ with functions on the base $\B$.
\end{proposition}

In what follows, we will need an explicit formula for the Poisson structure on the dual of a Lie algebroid.

\begin{proposition}[\cite{boucetta}]\label{poissonBracketFormula} 
Let $\A$ be a Lie algebroid. Then, for any $\alpha \in \A^*$ 
and for any smooth functions $f, g \in C^\infty(\A^*)$, one has
\begin{equation}\label{PoissonExplicit}
\begin{split}
\{f, g\}(\alpha) = & \; \langle \alpha,\lbr d^Ff(\alpha), d^Fg(\alpha)\rbr\rangle + \L_{\#(d^Ff(\alpha))} \left(g \circ \hat \alpha - \langle \hat\alpha, d^Fg(\hat\alpha)\rangle\right)\\
& - \L_{\#(d^Fg(\alpha))} \left(f \circ \hat \alpha - \langle \hat\alpha, d^Ff(\hat\alpha)\rangle\right),
\end{split}
\end{equation}
where $\hat \alpha$ is an arbitrary section of $\A^*$ extending $\alpha$, and $d^Ff(\alpha)$, $d^Fg(\alpha)$ are fiberwise differentials of $f$ and $g$ at $\alpha$ (i.e. differentials restricted to the tangent space of the fiber of $\alpha \in \A^*$), regarded as elements of $\A$.
\end{proposition}

Formula \eqref{PoissonExplicit} may be used as a definition in the infinite-dimensional case, provided that the expression itself makes sense (meaning that the fiberwise differential $d^Ff(\alpha)$ has to be identified with a unique element of $\A$ for each smooth function $f:\A^*\to \R$ and $\alpha\in \A^*$).

\begin{remark}
Also note that for an action algebroid (see Example \ref{ex:algebroids}(b)) formula \ref{PoissonExplicit} becomes
$$\{f,g\}(\alpha) = \langle \alpha, [d_\xi^Ff, d_\xi^Fg]_\g\rangle + q(f,g) - q(g,f),$$
where
$$q(f,g):= \langle \alpha,\L_{\# d^F f(\alpha)}(d^Fg(\hat\alpha))\rangle + \L_{\#(d^Ff(\alpha))} \left(g \circ \hat \alpha - \langle \hat\alpha, d^Fg(\hat\alpha)\rangle\right).$$
\end{remark}

\subsection{Euler--Arnold equations on Lie algebroids}\label{app:eul_arn_eqs}

Let $\A\to \B$ be a finite- or infinite-dimensional Lie algebroid and consider its smooth dual bundle\footnote{The smooth dual bundle corresponds to the standard dual bundle in the finite-dimensional case, while it has to be carefully defined case by case in the infinite-dimensional case.} $\A^*\to \B$. Let $\I:\A\to \A^*$ be an \emph{inertia operator} on $\A$, i.e. an invertible bundle morphism which is symmetric and positive definite with respect to the fiberwise dual pairing between $\A^*$ and $\A$. 
Note that an inertia operator $\I$ defines a vector bundle metric on $\A$ given by
$$\langle u,v\rangle := \langle \I(u),v\rangle$$
for any $u,v$ in the same fiber of $\A$. Since $\I$ is invertible, it induces a dual metric on $\A^*$:
$$\langle \alpha, \beta\rangle_{\A^*}:= \langle \alpha, \I^{-1}(\beta)\rangle = \langle \I^{-1}(\alpha), \I^{-1}(\beta)\rangle_\A$$
for any $\alpha,\beta$ in the same fiber of $\A^*$. We now consider the smooth function $\H\in C^\infty(\A^*)$ defined by
$$\H(\alpha):= \frac{1}{2}\langle \alpha, \alpha\rangle_{\A^*}.$$
We refer to such a function as the \emph{Euler-Arnold Hamiltonian for the metric $\metric_\A$}. Assume that $\H$ admits a well-defined Hamiltonian vector field $X_{\H}\in \vect(\A^*)$ with respect to the natural Poisson structure of $\A^*$, i.e. $df(X_\H) = \{\H,f\}$ for all $f\in C^\infty(\A^*)$.\footnote{The existence of a Hamiltonian vector field is not automatic for arbitrary smooth functions in the infinite-dimensional case.}

\begin{definition}
The Hamiltonian equation associated with the Poisson structure on $\A^*$ and the function $\H$, i.e.
\begin{equation}\label{dual_eul_arn}
\partial_t\alpha = X_{\H}(\alpha)\,,
\end{equation}
is called the \emph{groupoid Euler-Arnold equation on $\A^*$} corresponding to the metric $\metric_\A$.
\end{definition}

\begin{example}

When $\A$ is a Lie algebra, we get the standard notion of an Euler-Arnold equation on the dual of a Lie algebra.

\end{example}

Since the inertia operator $\I:\A\to \A^*$ is assumed to be an isomorphism of vector bundles, its inverse $\I^{-1}$ sends smooth solutions of equation \eqref{dual_eul_arn} in $\A^*$ to smooth curves in $\A$. 

\begin{proposition}
The inertia operator $\I$ yields a one-to-one correspondence between smooth solutions of the groupoid Euler-Arnold equation \eqref{dual_eul_arn} and smooth $\A$-geodesic curves in $\A$, i.e. smooth curves $x(t)\in \B$, $a(t)\in \A_{x(t)}$ such that
\begin{equation}\label{eul_arn}
  \begin{cases}
    \nabla^\A_{a}a(t) = 0, \\
    \partial_t x = \# a,
  \end{cases}
\end{equation}
where $\nabla^\A_a$ is the $\A$-covariant differentiation along $a(t)$ associated to the metric $\metric_\A$ and the Lie algebroid structure of $\A$.  
\end{proposition}

We refer to equations \eqref{eul_arn} also as the \emph{groupoid Euler-Arnold equations} on $\A$ corresponding to the metric $\metric_\A$.

\begin{remark}
If $\A$ is the Lie algebroid associated with some transitive Lie groupoid $\G$, solutions of equations \eqref{eul_arn} describe the velocity along a geodesic on any source fiber $\G_x$ with respect to the right-invariant Riemannian metric on $\G_x$ induced by $\metric_\A$.
\end{remark}

\subsection{Proof of Proposition \ref{prop:poisson_bracket_fluids}}

\begin{proposition}[= Proposition \ref{prop:poisson_bracket_fluids}]

The Poisson bracket of every two smooth functions $\F_1,\F_2:\mvect(M,\partial M)^*\to \R$ reads
$$\{\F_1,\F_2\} = \P(\delta\F_1,\delta \F_2),$$
where the Poisson tensor $\P$ is given as follows. For every two cotangent vectors $(\bu, [\bF]), (\bv, [\bg])\in T^*_{([\balpha],\, \bmu)}\mvect(M,\partial M)^*$ we have
\begin{equation}\label{app:pbf}
\P_{([\balpha], \,\bmu)}\left((\bu, [\bF]), (\bv, [\bg]) \right) = \sum_{j=1}^n\int_M \left( -d \alpha_j(u_j, v_j) + \L_{u_j}g_j - \L_{v_j}f_j\right)\mu_j,
\end{equation}
where $\balpha \in \mo(M,\partial M)$ is an arbitrary representative of the coset $[\balpha]$.

\end{proposition}

\proof
First, we observe that formula \eqref{app:pbf} is equivalent to
\begin{equation}\label{pbf2}
     \P_{([\balpha],\bmu)}((\bu,[\bF]),(\bv,[\bg])) =\sum_{j=1}^n\int_M \left(\alpha_j([u_j,v_j]) + \L_{v_j}(i_{u_j}\alpha_j-f_j) - \L_{u_j}(i_{v_j}\alpha_j-g_j)\right)\, \mu_j\,.
\end{equation}
Indeed, we can rewrite the first term in \eqref{app:pbf} using the identity $i_{[u,v]} = [\L_u, i_v]$. Thus, it suffices to derive \eqref{pbf2}.
Fix $([\balpha], \bmu)\in \mvect(M,\partial M)^*$ and two differentiable functions $\F_1$, $\F_2$. 
We extend $[\balpha]$ to the constant section $A:\mdens(M)\to \mvect(M,\partial M)^*$, $A(\bnu) = ([\balpha],\bnu)$, and we define sections $U_1$, $U_2$ of $\mvect(M,\partial M)\to \mdens(M)$ as
$$U_k(\bnu):= \delta^F\F_k(A(\bnu)),\quad k=1,2.$$
Since the bracket \eqref{sectionsBracket} on sections of $\mvect(M,\partial M)$ has the same form as for an action algebroid, we can compute the Poisson bracket in the dual bundle using formula \eqref{PoissonExplicit} in Appendix \ref{app:groupoids}:
\begin{equation}\label{PB1}
  \{\F_1, \F_2\}\left([\balpha], \bmu\right) =    \langle \balpha ,[\bu, \bv] \rangle\, + q (\F_1, \F_2) -  q (\F_2, \F_1),
\end{equation}
where 
\begin{equation}\label{sij}
  q(\F_k,\F_l) = \langle\balpha, \L_{\#U_k}U_l\rangle + \L_{\#U_k}(\F_l\circ A)(\bmu) - \L_{\#U_k}\langle A,U_l\rangle(\bmu).
\end{equation}
Here and below the pairing between multiphase forms and multiphase vector fields is given by \eqref{eq:spairing}, and the commutator of multiphase vector fields is defined componentwise.
Now, we consider a smooth curve $ \bmu_k(t) \in \mdens(M)$ such that $\bmu_k(0) = \bmu$ and such that the tangent vector to $\bmu_k(t)$ at $t=0$ is $\#U_k(\bmu)$. 
Then, since $A$ is constant in the fiber direction, we get
\begin{equation}\label{sijsum1}
\L_{\#U_k(\bmu)}  \left(\F_l \circ A\right)(\bmu) =\frac{d}{d t}\Big|_{t = 0}\,  \F_l(A(\bmu_k(t))) =  \langle {\delta^B  \F_l}([\balpha], \bmu), \#U_k(\bmu) \rangle.
\end{equation}
Further, we compute
\begin{equation*}
\begin{split}
\L_{\#U_k(\bmu)} \langle &A ,U_l \rangle(\bmu)  = \frac{d}{d t}\Big|_{t=0} \left\langle A(\bmu_k(t)) ,U_l(\bmu_k(t)) \right\rangle  = \frac{d}{d t}\Big|_{t=0} \sum\nolimits_{j=1}^n \int_M \alpha_j(U_l(\bmu_k(t))_j)\, \mu_{k,j}(t)\\
& = \sum\nolimits_{j=1}^n \int_M \alpha_j\left(\frac{d}{d t}\Big|_{t=0} U_l(\bmu_k(t))_j\right)\, \mu_j  + \sum\nolimits_{j=1}^n \int_M \alpha_j(U_l(\bmu)_j)\, \frac{d}{d t}\Big|_{t=0} \mu_{k,j}(t)\\
&= \left\langle \balpha, {\L}_{\#U_k(\bmu)} U_l \right\rangle  + \left\langle i_{U_l(\bmu)}\balpha,  \#U_k(\bmu) \right\rangle\,.
\end{split}
\end{equation*}
Substituting this, along with \eqref{sijsum1}, into \eqref{sij}, we get
\begin{equation}\label{sij2}
q(\F_k, \F_l) := \left\langle \delta^B  \F_l([\balpha], \bmu)-  i_{U_l(\bmu)}\balpha,  \#U_k(\bmu)\right\rangle.
\end{equation}
Finally, plugging this into \eqref{PB1} and using that $U_l(\bmu) =  \delta^F\F_{l}([\balpha] , \bmu)$, we get \eqref{pbf2}.

\proofend

\end{appendices}

\newpage

\bibliographystyle{plain}

\end{document}